\documentclass{article}
\usepackage{graphicx}
\title{A Proof of the Inverse and Strong Littlewood Conjectures}
\author{Abdulaziz E. Alsalem\thanks{University of Warwick, abdulaziz.alsalem@warwick.ac.uk}}
\usepackage{amssymb}
\usepackage{amsmath}
\numberwithin{equation}{section}
\usepackage{latexsym}
\usepackage[absolute,overlay]{textpos}
\usepackage{setspace}
\usepackage{amsthm}
\usepackage{amsfonts}
\usepackage{mathrsfs}
\usepackage{eucal}
\usepackage{url}
\usepackage{needspace}
\newtheorem{theorem}{Theorem}[section]
\newtheorem{corollary}[theorem]{Corollary}
\newtheorem{lemma}[theorem]{Lemma}
\newtheorem{proposition}[theorem]{Proposition}
\newtheorem{conjecture}[theorem]{Conjecture}
\theoremstyle{definition}
\newtheorem{definition}[theorem]{Definition}
\newtheorem{question}[theorem]{Question}

\date{}
\begin{document}
\maketitle
\begin{abstract}
We prove the strong and inverse Littlewood conjectures as stated by Green. The former is: for $A\subset\mathbb{Z}$ of size $N$, \[\lVert \widehat{1_A} \rVert_1\geq \Bigl( \frac{4}{\pi^2}-o(1)\Bigr) \log N,\]
which improves the asymptotic $c$ in $\lVert \widehat{1_A} \rVert_1\geq c\log N$ from its current literature bound of $0.1709\dots$ to $4/\pi^2\approx0.405$. The latter is: if $\lVert \widehat{1_A} \rVert_1\leq K\log N$, then $1_A$ is a signed combination of $O_{K}(1)$ indicators of progressions outside $o_K(N)$ points. In fact we prove stronger forms of both statements; in particular, for the former, we show that $\lVert \widehat{1_A} \rVert_1\geq \lVert \widehat{1_{[N]}} \rVert_1$ for large $N$. We show that our inverse theorem is qualitatively best possible, with Petridis's stronger form of the conjecture proved false, and address a question of Wooley on exponential sums over Beatty sequences. The paper is fully formalised in Lean.
\end{abstract}
\newpage
\tableofcontents
\newpage
\section{Introduction}
\paragraph{History}
In 1948, Hardy and Littlewood~\cite{hardy_new_1948} posed the Littlewood conjecture: There is an absolute $c>0$ such that for nonempty $A\subset\mathbb{Z}$ of size $N$, \[\lVert \widehat{1_A} \rVert_1\geq c\log N.\]
After a few decades of partial results, the conjecture was proved by Konyagin~\cite{konjagin_problem_1982} and McGehee--Pigno--Smith~\cite{mcgehee_hardys_1981} independently in 1981. The latter proved that one may take $c\approx 0.033$. Soon after, Yabuta improved this to $c\approx0.1295$ in 1982.\footnote{See~\cite{bloom_green_2026} and the references therein for more on the history.} It then took almost half a century for this bound to move again, when Bloom--Green~\cite{bloom_green_2026} proved the asymptotic bound $c\approx 0.1709$ in 2026. In spite of this slow progress, our Theorem~\ref{4.6} is stronger than the statement $c=4 /\pi^2$ asymptotically.\\ 
In 2014, Green~\cite{green_approximate_2014} asked what structure $\lVert \widehat{1_A} \rVert_1\ll\log N$ forces on $A$, and subsequently wrote that if $A$ were forced to be a union of some progressions (up to an exceptional set), the result would have `applications to questions in combinatorial number theory'. The year before, Petridis~\cite{petridis_l1_2013} asked, noting that it arose from conversation with Green, whether an analogue of this holds, with exceptional set of size at most $\exp( \lVert \widehat{1_A} \rVert_1^\eta)$ for some absolute $1/2\leq\eta<1$ (see Question~\ref{5.1}).\footnote{Petridis's form is strictly stronger than Conjecture~\ref{1.2}.} The inverse Littlewood conjecture as it appears in Conjecture 6.1 of Bloom--Green~\cite{bloom_green_2026} posits that the exceptional set is instead of size $o_K(N)$. Remarkably, the form of the conjecture as it appears in \cite{bloom_green_2026} is true and indeed can be strengthened substantially, but the formulation in Petridis, described in~\cite{bloom_green_2026} as `very similar (but slightly stronger)', is in fact false. See Proposition~\ref{5.2}.

\paragraph{Statements}
The precise statements of the conjectures~\cite{bloom_green_2026, green_open_2026} are Conjecture~\ref{1.1}\ and Conjecture~\ref{1.2} below\footnote{Our statement of the inverse conjecture is slightly different from Bloom--Green's, but is easily seen to be equivalent to theirs; see~\cite[Conjecture 6.1]{bloom_green_2026}.}; the stronger forms are respectively Theorems~\ref{4.6} and~\ref{3.15}.\footnote{Still stronger variants of both Theorem~\ref{3.15} and Theorem~\ref{4.6}, as well as of Theorem~\ref{3.1}, are proved in~\cite{alsalem_every_2026}.} We give a brief outline of the proof of each conjecture; the key tool is Theorem~\ref{3.1} in both.\footnote{In fact Theorem~\ref{3.1} implies both the inverse conjecture and the strong conjecture. Indeed it implies the stronger bound with error $O(1)$; see Proposition~\ref{4.2}.} Henceforth, nonemptiness will be implicit in the phrase `$A\subset\mathbb{Z}$ has size $N$'.

\begin{conjecture}[Strong Littlewood Conjecture]
\label{1.1}
If $A\subset\mathbb{Z}$ has size $N$, then \[\lVert \widehat{1_A} \rVert_1\geq \Bigl( \frac{4}{\pi^2}-o(1)\Bigr) \log N.\]
\end{conjecture}
We use the language of Section 4.\par\nopagebreak[4]
\proof[Proof Outline]
Use Theorem~\ref{3.1} to obtain the asymptotic bound in Proposition~\ref{4.2}, which gives the conjecture. For the stronger Theorem~\ref{4.6}, Corollary~\ref{4.5} states that a set whose norm is $\leq\lVert \widehat{1_{[N]}} \rVert_1+w$ differs from a progression in at most $Ce^{Cw}$ points. A sequence of counterexamples with $N\to\infty$ differs from a sequence of progressions in a bounded number of points. Along a subsequence, $\lVert \widehat{1_A} \rVert_1 -\lVert \widehat{1_{[N]}} \rVert_1$ converges to a term that is at least $\mathcal{E}(G)$ for some diagram $G$. We show that $\mathcal E(G)\leq 0$, and Proposition~\ref{4.9} shows that $\mathcal E(G)\geq 0$ with equality only for intervals. From the equality, we proceed to prove that $A$ is a progression for large $N$, and this contradiction gives the claim.

\begin{conjecture}[Inverse Littlewood Conjecture]
\label{1.2}
If $A\subset\mathbb{Z}$ has size $N$ and $\lVert \widehat{1_A} \rVert_1\leq K\log N$ for some fixed $K>0$, then for some $m\ll_K 1$, there are progressions $P_1,\dots,P_m$ each of size at most $N$, and $\varepsilon_1,\dots,\varepsilon_m\in\{-1,1\}$ such that \[1_A=\sum_{1\leq i\leq m} \varepsilon_i1_{P_i}\]
outside a set of size $o_K(N)$.
\end{conjecture}
We use the language of Section 2.
\proof[Proof Outline]
Take $f=\widehat{1_A}$ and $\eta>0$. Proposition~\ref{2.3}(a) and Corollary~\ref{2.5} give, for large $N$, a point $t\in[\nu,N^\eta/\nu]$, with $\nu$ as in Theorem~\ref{3.1}, at which the maximal function of $H_f$ is bounded. At this $t$, Theorem~\ref{3.1} gives a progression sum differing from $1_A$ on at most $N^\eta$ points.

\paragraph{Organisation and Conventions}
The paper is organised as follows. Section 2 develops the functions on the different domains we need: the integers and the $n$-dimensional torus, particularly of dimension one. Section 3 states and proves Theorem~\ref{3.1} and then shows how it implies the inverse conjecture. It concludes with some applications of our tools, particularly to questions of Petridis and Wooley, as well as an extension of a result on colouring to a larger class of sets. Section 4 introduces diagrams in some detail before reducing the strong theorem to a statement about diagrams and ultimately proving it. Finally, the paper concludes with Section 5 on further questions, followed by acknowledgements and a note on the tools the author used.

We now outline some conventions. We write $I(m)$ for the set $\{n \in\mathbb{Z}:n\leq m\}$, $[N]=\{1,2,\dots,N\}$ and $\operatorname{supp}g=\{g\neq0\}$ (a.e.). Except in the proof of Proposition~\ref{5.2}, we will avoid denoting integer intervals by $[a,b]$ due to the possible confusion, instead writing the intersection with $\mathbb Z$ out. For norms, $\lVert \cdot\rVert_p$ will stand for either $\lVert \cdot \rVert_{L^p(\mathbb{T})}$ or $\lVert \cdot \rVert_{\ell^p(\mathbb{Z})}$ according as the function is defined on $\mathbb{T}= \mathbb{R}/\mathbb{Z}$ or $\mathbb{Z}$ respectively. For real $x$, $\lVert x \rVert_\mathbb{T}:=\inf_{k \in\mathbb{Z}}\lvert x-k \rvert$. Integrals against $d\theta$ will always be evaluated over $\mathbb{T}$ unless stated otherwise, so that we drop the bounds. We will usually write $ds$ for Lebesgue measure on the line. We write `for large $t$' to mean `for sufficiently large $t$'. By $e(\theta)$ we mean $e^{2\pi i\theta}$. For $f\in L^2(\mathbb{T})$ and $a\in\ell^1(\mathbb{Z})$, we define the Fourier coefficients and transform of $f$ and $a$ respectively by \[\widehat{f}(n)=\int f(\theta)e(-n\theta)\,d\theta,\qquad \widehat{a}(\theta)=\sum_{n\in\mathbb{Z}} a(n)e(-n\theta).\]
For $h\in\mathbb{Z}$, we define the translation and difference operators, \[\tau_ha(n):=a(n-h),\quad \delta_ha(n)=a(n)-\tau_ha(n)\]
and make use of their standard identities involving Fourier transforms. Each progression comes with a unique (positive) difference, except in the degenerate case of singletons, which may be given any positive integer difference. As usual $x_+$ will denote the positive part; $\log_+x$ will denote $\max(\log x,0)$ with $\log_+(0)=0$. We use the usual combinatorial notions of asymptotic notation; see the prologue of~\cite{tao_additive_2006} for detail on this and on progressions. For a power or Laurent series $W$, we write $[z^k]W$ for the coefficient of $z^k$ in $W$, and similarly $[z^kw^m]W$. Finally, we write $\mathbb{E}_x,M_x$ respectively for the restrictions of expectation and of the Mahler measure of Section~\ref{Mahler} to the variable $x$ with others fixed.

\section{Functions}\label{Machinery}
We develop in this section the machinery the rest of the paper will require. Section 2.1 studies various objects associated with $\mathbb{T}$, including $H_f$, $u_s$ and thick progressions, all of which serve Theorem~\ref{3.1}. Section 2.2 then considers functions on $\mathbb{Z}$, most fundamentally progression sums, which Sections 3 and 4 construct and use respectively. Section 2.3 concerns the $n$-dimensional torus and functions on it, particularly Mahler measure. It is used mainly in Sections 4.2 and 4.3 to bound diagrams.
\subsection{Functions on $\mathbb{T}$}\label{Hf}
The functions defined below will be a key tool in what follows, principally because the integral of $H_f$ against $ds/s$ is $\pi$ times the $L^1(\mathbb{T})$ norm of $f$, so that bounds on the latter bound the former on average over $\log s$. This bound is used in the proof of Theorem~\ref{3.15}.
\begin{definition}
\label{2.1}
For $s>0$ and $f\in L^2(\mathbb{T})$, we define\footnote{Similar functions were studied by Klemeš \cite[Theorem 1.2]{klemes_finite_2002}, though he did not give them a name.} \[H_f(s)=s  \int \log(1+\lvert f(\theta) \rvert^2/s^2)\,d\theta.\]
\end{definition}
$H_f(s)$ is seen to be continuous on $(0,\infty)$, by the dominated convergence theorem.
We often write $F(\theta,s)$ for the integrand $\log(1+ \lvert f(\theta) \rvert^2/s^2)$.
\Needspace{12\baselineskip}
$H_f$ of course depends only on $\lvert f \rvert$, so that $ H_f=H_{\lvert f \rvert}=H_{\bar{f}} $. We also have $0\leq H_f(s)\leq\lVert f \rVert_2^2/s$. 
\begin{definition}
\label{2.2}
Let $t>0$ and $\nu \in\{2,3,\dots\}$. We define the maximal function \[\mathcal{M}_\nu H_f(t):=\sup \left\{ \frac{1}{\log(y/x)}\int_{x}^{y}H_f(s) \frac{ds}{s}:  t/\nu\leq x< t< y\leq \nu t\right\}.\]
The supremum is always finite: $H_f(s)\leq\nu\lVert f  \rVert_2^2/t$ on $[t/\nu,\nu t]$.
\end{definition}

We need some results on how bounds on $H_f$ control $f$ and how they interact with integer coefficients.
\begin{proposition}
\label{2.3}
Let $f\in L^2(\mathbb{T})$.\\
(a) $\int_{0}^{\infty}H_f(s)\,ds/s=\pi\lVert f \rVert_1$.\\
(b) For $s>0$, $\lvert \{\lvert f \rvert\geq s\} \rvert\leq H_f(s)/s\log2$.\\
(c) For $s>0$, $\int_{\{\lvert f \rvert<s\}}\lvert f \rvert^2\,d\theta\leq 2sH_f(s)$.
\end{proposition}
\begin{proof}
(a) By Tonelli's theorem and the substitution $s=\lvert f(\theta) \rvert r$, it suffices that $\int_{0}^{\infty}\log(1+r^{-2})\,dr=\pi$; integrate by parts. (b) $F(\theta,s)\geq\log2$ on $\{\lvert f \rvert\geq s\}$. (c) On $\{\lvert f \rvert<s\}$, $\lvert f \rvert^2\leq 2s^2F(\theta,s)$, as $\log(1+u)\geq u\log2\geq u/2$ for $0\leq u\leq1$ by concavity.
\end{proof}

\begin{lemma}
\label{2.4}
Let $\varphi:\mathbb{R}\to[0,\infty)$ be integrable and $B>0$. The set \[\left\{ r\in\mathbb{R}:\text{there are } r_{1}<r<r_{2} \text{ with } \int_{r_{1}}^{r_{2}}\varphi(s)\,ds>(r_{2}-r_{1})B \right\}\] is open, and its Lebesgue measure is at most $\frac{3}{B}\int_\mathbb{R} \varphi(s)\,ds$.
\end{lemma}
\begin{proof}
Use the uncentred Hardy--Littlewood maximal inequality~\cite[Theorem 2.1.6]{grafakos_classical_2014}.
\end{proof}

\begin{corollary}
\label{2.5}
Let $H:(0,\infty)\to[0,\infty)$ have $\int_{0}^{\infty} H(s)\,ds/s<\infty$ and let $B>0$. Every bounded interval $J\subset\mathbb{R}$ with $\lvert J \rvert> \frac{3}{B}\int_{0}^{\infty}H(s)\,ds/s$ contains a point $r$ such that
\[\int_{x}^{y} H(s) \frac{ds}{s}\leq B \log \frac{y}{x}\qquad \text{whenever } 0<x<e^{r}<y.\]
In particular, for $f\in L^2(\mathbb{T})$, each bounded $J$ with $\lvert J \rvert>3\pi\lVert f \rVert_1/B$ contains an $r$ with $\mathcal{M}_\nu H_f(e^{r})\leq B$ for every $\nu \in\{2,3,\dots\}$.
\end{corollary}

\begin{proof}
Apply Lemma~\ref{2.4} to $\varphi(r)=H(e^{r})$ and substitute $s=e^{r}$. For $H=H_f$ use Proposition~\ref{2.3}(a).
\end{proof}

We need some results on outer functions; see~\cite[Ch.~II]{garnett_bounded_2007} and~\cite[Ch.~17]{rudin_real_1987}. Outer functions remain an essential tool for Littlewood problems. McGehee, Pigno and Smith~\cite{mcgehee_hardys_1981}, Bloom--Green~\cite{bloom_green_2026} and Konyagin~\cite{konjagin_problem_1982} all use varying forms of them in their constructions; we follow suit. The functions $u_s$ below are used in the proof of Proposition~\ref{2.15} and in Lemma~\ref{3.3}.
Let $f\in L^2(\mathbb{T})$ and $s>0$.
\begin{definition}\label{2.13}
For $z\in\mathbb{D}$, the open unit disc, define \[U_s(z)=\exp\left( -\frac{1}{2}\int  \frac{e(\theta)+z}{e(\theta)-z}F(\theta,s)\,d\theta \right).\]
\end{definition}
$U_s$ is holomorphic on $\mathbb{D}$ with $\lvert U_s \rvert\leq1$, so that the limit $u_s(\theta)=\lim_{r\uparrow1}U_s(re(\theta))$ exists for a.e. $\theta\in\mathbb{T}$.  
\begin{proposition}
\label{2.14}
Let $c_s=\exp(-H_f(s)/2s)$.\\ 
(a) $\lvert u_s \rvert=(1+\lvert f \rvert^2 /s^2)^{-1/2}$ a.e.; in particular, $\lvert u_s \rvert\leq1$.\\ 
(b) $\widehat{u_s}(n)=0$ for $n<0$, and $\widehat{u_s}(0)=c_s$.\\
(c) $\lVert u_s-c_s \rVert_2^2\leq\lVert u_s-1 \rVert_2^2\leq H_f(s)/s$.\\
(d) $ \lVert u_sf \rVert_2^2\leq sH_f(s)$.\\ 
(e) $ \lvert \widehat{u_sf}(n)-c_s\widehat{f}(n)\rvert ^2\leq \lVert \widehat{f}1_{I(n-1)} \rVert_2^2H_f(s)/s $ for each $n \in\mathbb{Z}$.
\end{proposition}

\begin{proof}
(a)--(d) are either immediate or standard results. For (e), write $\widehat{u_sf}(n)=\sum_{m\geq0}\widehat{u_s}(m)\widehat{f}(n-m)$, then use the Cauchy--Schwarz inequality and (c).
\end{proof}

\begin{proposition}
\label{2.15}
There are absolute $c_0>0,\,C_0>1$ with the following property. Let $ f\in L^2(\mathbb{T}),\,m \in\mathbb{Z} $ and $\alpha\geq0$, and let $b:\mathbb{Z}\to\mathbb{Z}$ satisfy $\lVert (\widehat{f}-b)1_{I(m)} \rVert_2^2\leq\alpha$. Then $H_f(s)\geq c_0$ for $s\in[C_0(1+\alpha),\lVert b1_{I(m)}\rVert_2^2]$. If $\lVert b 1_{I(m)} \rVert_2^2\geq C_0(1+\alpha)$ then\[\lVert f \rVert_1\geq \frac{c_{0}}{\pi}\log \frac{{\lVert b 1_{I(m)} \rVert_2^2}}{C_0(1+\alpha)}.\]
\end{proposition}
\begin{proof}
Take $C_{0}=64$ and suppose $H_f(s)<1 /64$. Let $n_*$ be the least integer with $\lVert b 1_{I(n_*)} \rVert_2^2\geq s$ and put $X=I(n_*)\cap\operatorname{supp}b$. Since $\lVert \widehat{f}1_{I(n_*-1)} \rVert_2\leq \sqrt{s}+\sqrt{\alpha}$, Proposition~\ref{2.14}(e) gives $\lvert \widehat{u_sf}(n)-c_s\widehat{f}(n) \rvert< 1 /4$ on $X$. As $c_s>1  /2$ and $\lvert b \rvert\geq1$ there, (d) gives $\sqrt{sH_f(s)}\geq\lVert b 1_X \rVert_2/4-\sqrt{\alpha}\geq\sqrt{s} /8$, a contradiction. Integrate using Proposition~\ref{2.3}(a).
\end{proof}

In Section 3 we cover the set where $\lvert f\rvert$ is large by sets of the following kind, outside the support of a remainder whose Fourier coefficients are small in $\ell^4(\mathbb{Z})$ (Lemma~\ref{3.7}). 
\begin{definition}
\label{2.16}
A \textit{thick progression} of rank at most $k$ is a set \[\mathscr{Q}=[-\omega,\omega]+\sum_{1\leq i\leq k}\{-L_i,\dots,L_i\}\cdot\theta_i\subset\mathbb{T} \quad(\omega>0,\, L_i\in\mathbb{Z}^+, \,\theta_i\in\mathbb{T}).\]
\end{definition}

The compact symmetric set $\mathscr{Q}$ contains $0$ and has positive measure. Its $j$-fold sumsets $j\mathscr{Q}$ have parameters $j\omega,jL_i$, giving \begin{equation}\label{e2c}\lvert j\mathscr{Q} \rvert\leq j^{k+1}\lvert \mathscr{Q} \rvert\quad (j\geq 1).\end{equation}

\begin{proposition}
\label{2.17}
Let $a,\Lambda>0$. There are $C,c,k>0$ depending only on $a,\Lambda$ such that for sufficiently large $t$, if $E\subset\mathbb{T}$ is measurable with $\lvert E \rvert\leq\Lambda/t$ and $\lVert 1_E*1_E \rVert_2^2\geq a/t^3$, then there is a thick progression $\mathscr{Q}$ of rank at most $k$ with $\lvert \mathscr{Q} \rvert\leq C/t$ and $\lvert \mathscr{Q}\cap E \rvert\geq c/t$.
\end{proposition}
\begin{proof}
For a prime $q$, let $J=\left[ - 1/2q, 1/2q \right)$, so that the arcs $x /q+J$, $x\in\mathbb{Z}/q\mathbb{Z}$, partition $\mathbb{T}$.
Let $W$ be the set of $x$ with $\lvert E\cap(x /q+J) \rvert\geq 1 /2q$ and $E'= \bigcup_{x\in W}(x /q+J)$; approximating $E$ by finite unions of arcs gives $\lvert E\triangle E' \rvert\to0$ as $q\to\infty$, where $\triangle$ is the symmetric difference. Let $r(y)$ be the number of $(u,u')\in W^2$ with $u+u'=y$. As $1_{E'}*1_{E'}=1_J* \sum_{y} r(y)1_{y /q+J}$, for large $q$ we get $\sum_{y}r(y)^2\geq q^3 \lVert 1_{E'}* 1_{E'} \rVert_2^2\gg q^3 /t^3$ and $\lvert W \rvert\ll q /t$. By the Balog--Szemerédi--Gowers theorem~\cite[Theorem 2.31]{tao_additive_2006}, some $X\subset W$ has $\lvert X \rvert\gg q /t$ and $\lvert X+X \rvert\ll\lvert X \rvert$. By the Green--Ruzsa theorem~\cite[Theorem 1.1]{green_freimans_2006}, $X\subset H+P$ for a subgroup $H$ and a set $P= \left\{ x_{0}+ \sum_{i\leq d} n_ix_i:0\leq n_i<L_i\right\}$ with $d\ll 1$ and $\lvert H+P \rvert \ll q/t<q$; as $q$ is prime, $H=\{0\}$. The thick progression \[\mathscr{Q}=\left[ -\frac{1}{2q}, \frac{1}{2q} \right]+\{0,\pm x_{0} /q\}+\sum_{i\leq d}\{-L_i,\dots,L_i\}\cdot\frac{x_i}{q}\] has rank at most $d+1$ and measure at most $3^{d+1}\lvert P \rvert /q\ll 1 /t$. It contains $x /q+J$ for every $x \in X$, so $\lvert \mathscr{Q}\cap E \rvert\geq \lvert X \rvert /2q\gg 1/t$.
\end{proof}

\begin{proposition}
\label{2.18}
Let $\mathscr{Q}$ be a thick progression of rank at most $k$ and $\varepsilon>0$. There are $j=j(k,\varepsilon)$ and a probability measure $\mu$ on $\mathbb{Z}$ such that\\
(a) $\mu(\{x\})\leq j^{k+1}\lvert \mathscr{Q} \rvert$ for every $x$.\\ 
(b) $\widehat{\mu}$ is real, even and $[0,1]$-valued.\\ 
(c) $\widehat{\mu}\geq1-\varepsilon$ on $\mathscr{Q}$ and vanishes outside $ j\mathscr{Q}$.
\end{proposition}
\begin{proof}
Choose $n_{0}\geq1$ with $(1+\varepsilon)^{n_{0}}>(n_{0}+1)^{k+1}$, and put $j=2n_{0}$. By \eqref{e2c}, some $V=n\mathscr{Q}$ with $1\leq n\leq n_{0}$ has $\lvert V+ \mathscr{Q} \rvert\leq(1+\varepsilon)\lvert V \rvert$. Let $\mu(\{x\})=\lvert \widehat{1_V}(x) \rvert^2 /\lvert V \rvert$. By Parseval's identity, $\mu$ is a probability measure, $\mu(\{x\})\leq\lvert V \rvert\leq j^{k+1}\lvert \mathscr{Q} \rvert$, and $\widehat{\mu}(\theta)=\lvert V \cap(V+\theta) \rvert /\lvert V \rvert$. This is even, lies in $[0,1]$ and vanishes off $V-V\subset j\mathscr{Q}$; and for $\theta\in\mathscr{Q}$, it is at least $1-\varepsilon$, since $V \cup(V+\theta)\subset V+\mathscr{Q}$.
\end{proof}

\begin{lemma}
\label{2.19}
For $0<c\leq1$, there is $k=k(c)$ such that if $\mathscr{Q}$ is a thick progression and $I\subset \mathbb T$ is an arc with $\lvert \mathscr{Q}\cap I \rvert>c\lvert I \rvert$, then $I\subset k\mathscr{Q}$.
\end{lemma}

\begin{proof}
Let $\tilde{I}\subset\mathbb{R}$ be a closed interval of length $\lvert I \rvert$ with image $\bar{I}$ in $\mathbb{T}$, and let $X$ be the set of $x\in\tilde{I}$ with $x+\mathbb{Z}\in\mathscr{Q}$. Put $x_{0}=\min X,\,d=\max X-x_{0}$ and $n=\lceil 1 /c \rceil$. As $n\lvert X \rvert>\lvert I \rvert\geq d$, a result of Macbeath~\cite{macbeath_1953} shows that every residue modulo $d$ is that of a sum of $n$ elements of $X-x_{0}$. As $\lvert I \rvert<nd$, this gives $\tilde{I}\subset x_{0}+n(X-x_{0})+\{-2n,\dots,2n\}\cdot d$. Modulo $1$, we have $x_{0}\in\mathscr{Q}$; $X-X$ and $\pm d$ lie in $2\mathscr{Q}$, so $I\subset(6n+1)\mathscr{Q}$. 
\end{proof}

\Needspace{15\baselineskip}
\begin{proposition}
\label{2.20}
Let $0<\varepsilon<1/2, \ \Gamma\geq4$ with $k=k(\varepsilon/\Gamma)$ as in the above lemma, and let $\mathscr{Q}$ be a thick progression with $\lvert \mathscr{Q} \rvert\leq\varepsilon$. If $\varphi,\psi\in L^\infty(\mathbb{T})$ with $\varphi$ vanishing outside $\mathscr{Q}$, then for every $m \in\mathbb{Z}$, where $S_{I(m)}\varphi\in L^2(\mathbb{T})$ has Fourier coefficients $\widehat{\varphi}1_{I(m)}$, we have \[\lvert \langle S_{I(m)}\varphi,\psi \rangle \rvert\leq \lVert \varphi \rVert_2 \lVert \psi1_{k\mathscr{Q}} \rVert_2+(2\varepsilon\lVert \varphi \rVert_\infty\lVert \varphi \rVert_1)^{1/2}\lVert \psi \rVert_2+C\Gamma^{-1}\lVert \varphi \rVert_1\lVert \psi \rVert_\infty\] with $C$ absolute.
\end{proposition}

\begin{proof}
Replacing $\varphi,\psi$ by $e(-m\cdot)\varphi,\,e(-m\cdot)\psi$, we may take $m=0$; put $S=S_{I(0)}$. Let $\mathcal{J}$ be the set of maximal dyadic intervals $J\subset[0,1)$ with $\lvert \mathscr{Q}\cap J \rvert>\varepsilon\lvert J \rvert$. As $\lvert \mathscr{Q} \rvert\leq\varepsilon$, each $J\in\mathcal{J}$ has $\lvert \mathscr{Q}\cap J \rvert\leq2\varepsilon\lvert J \rvert$; the $J\in\mathcal{J}$ are disjoint, and by Lebesgue's differentiation theorem, they cover almost all of $\mathscr{Q}$. Let $\Gamma J$ be the arc with the same centre $c_J$ as $J$ and length $\min(1,\Gamma\lvert J \rvert)$. Then $\lvert \mathscr{Q}\cap\Gamma J \rvert>(\varepsilon /\Gamma)\lvert \Gamma J \rvert$, so $\Gamma J\subset k\mathscr{Q}$ by Lemma~\ref{2.19}.

Let $g$ be the mean of $\varphi$ over $J$ on each $J\in\mathcal{J}$ and $0$ elsewhere, and let $\beta_J=(\varphi-g)1_J$. Then $\varphi=g+\sum_{J}\beta_J$, $\lVert g  \rVert_2^2\leq2\varepsilon \lVert \varphi \rVert_\infty\lVert \varphi \rVert_1$, $\int\beta_J=0$ and $\sum_{J}\lVert \beta_J \rVert_1\leq2 \lVert \varphi \rVert_1$. For $x \notin\Gamma J$, we have $S\beta_J(x)=\int_J\beta_J(y)(K(x-y)-K(x-c_J))\,dy$ with $K(z)= (1-e(-z))^{-1}$, and $\lvert K'(z) \rvert\ll \lVert z \rVert_\mathbb{T}^{-2}$, so $\int_{\mathbb{T}\setminus\Gamma J}\lvert S\beta_J \rvert\ll \Gamma^{-1} \lVert \beta_J \rVert_1$.

Finally, the integral of $\lvert S\varphi\bar{\psi}\rvert$ over $k\mathscr{Q}$ is at most $\lVert \varphi \rVert_2 \lVert \psi 1_{k\mathscr{Q}} \rVert_2$. On $\mathbb{T}\setminus k\mathscr{Q}$, which lies in every $\mathbb{T}\setminus\Gamma J$, the term $Sg$ contributes at most $\lVert g \rVert_2\lVert \psi \rVert_2$ and the terms $S\beta_J$ at most $O(\Gamma^{-1}\lVert \varphi \rVert_1\lVert \psi \rVert_\infty)$ in total. 
\end{proof}
Section 4 replaces $f$ by the following truncation $f_r$, which decreases $\pi \lVert f\rVert_1$ by exactly $\int_0^r H_f(s)\,ds/s$ but stays close to $f$ in $L^2(\mathbb{T})$ when $rH_f$ is small above $r$. Recall that $F(\theta,s)=\log(1+\lvert f(\theta) \rvert^2/s^2)$.
\begin{lemma}
\label{4.1}
Let $f\in L^2(\mathbb{T})$ and $r>0$. Define $ f_r\in L^2(\mathbb{T}) $ by $f_r(\theta)= \frac{f(\theta)}{\pi\lvert f(\theta) \rvert}\int_{r}^{\infty}F(\theta,s)\,ds$ when $f(\theta)\neq0$ and $f_r(\theta)=0$ otherwise. Then $\lvert f_r\rvert\leq\lvert f \rvert$ and \[\pi\lVert f_r \rVert_1= \pi\lVert f \rVert_1-\int_{0}^{r}H_f(s) \frac{ds}{s},\qquad\lVert f-f_r \rVert_2^2\leq 12r^2\int_{r}^{\infty}H_f(s) \frac{ds}{s^2}.\]
\end{lemma}
\begin{proof}
The identity $\int_{0}^{\infty}F\,ds= \pi\lvert f \rvert$ from Proposition~\ref{2.3}(a) gives $\lvert f-f_r \rvert=\lvert f \rvert-\lvert f_r \rvert=\pi^{-1} \int_{0}^{r}F\,ds$. Integrating gives the $L^1(\mathbb{T})$ identity.

Put $x=\lvert f(\theta) \rvert /r$ and $K=\int_{r}^{\infty}F \,ds/s$. If $x\leq2$, integration on $[r,2r]$ gives $K\geq (\log2)\log(1+x^2 /4)\geq (\log2)x^2 /8$, so $\lvert f-f_r \rvert^2\leq r^2x^2\leq 12r^2K$. If $x>2$, integrating $2\log(rx/s)$ on $[r,rx]$ gives $K\geq\log^2x$, while \[\lvert f-f_r \rvert\leq \pi^{-1}\int_{0}^{r}\log(2r^2x^2 /s^2)\,ds= \frac{r}{\pi}(2+\log2+2\log x)\leq \sqrt{12}r\log x.\]Integrate the squared bound in $\theta$ to obtain the result. 
\end{proof}

\subsection{Functions on $\mathbb{Z}$}\label{intfun}
\begin{definition}
\label{2.6}
Let $P_j\ (1\leq j\leq n)$ be progressions (not necessarily distinct). A \textit{progression sum} is a combination of the form $\mathscr{P}=\sum_{j}\varepsilon_j1_{P_j}$, where $\varepsilon_j\in\{-1,1\}$.
\end{definition}

The $P_j$ are the \textit{terms} of the progression sum, called \textit{positive} when $\varepsilon_j=1$. We allow summing over an empty index set, so that $0$ is a progression sum.

\begin{proposition}
\label{2.7}
Let $Q_{0},d_{1},\dots,d_k\geq1$ be integers and $\lambda\geq1$. There is a set $ E\subset\{1,2,\dots,k\} $ such that $Q=\operatorname{lcm}(\{Q_{0}\}\cup\{d_i:i \in E\})$ satisfies $Q\leq\lambda^kQ_0$ and $d_i/\gcd(Q,d_i)>\lambda$ for every $i\notin E$. Consequently for $i\notin E$, a progression with difference $d_i$ contains at most $\ell/\lambda+1$ of any $\ell$ consecutive elements of a residue class $\bmod Q$.
\end{proposition}
\begin{proof}
Let $E$ be maximal among the subsets satisfying $\operatorname{lcm}(\{Q_{0}\}\cup\{d_i:i\in E\})\leq\lambda^{\lvert E \rvert}Q_{0}$ (this class is nonempty: take $E=\varnothing$). This gives the first condition. If the second condition did not hold, then $\operatorname{lcm}(Q,d_i)=Qd_i/\gcd(Q,d_i)\leq\lambda^{\lvert E \rvert+1}Q_{0}$ for some $i\notin E$, contradicting maximality of $E$.

For the consequence, by the Chinese remainder theorem, a progression with difference $d_i$ intersects each class $x+Q\mathbb{Z}$ inside a single class $\bmod{\operatorname{lcm}(Q,d_i)}=Qd_i/\gcd(Q,d_i)$. Thus it contains at most one of every $d_i/\gcd(Q,d_i)>\lambda$ consecutive elements of $x+Q\mathbb{Z}$.
\end{proof} 

\begin{proposition}
\label{2.8}
Let $P_{1},\dots,P_k$ be progressions with differences $d_{1},\dots,d_k$, and let $\psi:\{0,1\}^k\to\mathbb{Z}$ satisfy $\psi(0,\dots,0)=0$ with $\lvert \psi \rvert\leq M$ for some integer $M>0$. Then $n\mapsto \psi(1_{P_{1}}(n),\dots,1_{P_k}(n))$ is a progression sum with at most $3^kM$ terms, each of the form $P_S$ where $P_S=\bigcap_{i\in S}P_i$ is nonempty and has difference $\operatorname{lcm}\{d_i:i\in S\}$ where $\varnothing\neq S \subset\{1,\dots,k\}$. 
\end{proposition}
\begin{proof}
We use M\"obius inversion on subsets of $\{1,\dots,k\}$. $\psi(1_E)=\sum_{S \subset E}c_S$ for each $E$, where $c_S=\sum_{T\subset S}(-1)^{\lvert S \setminus T \rvert}\psi(1_T)$, $c_\varnothing=0$ and $\lvert c_S \rvert\leq2^{\lvert S \rvert}M$. Write $J(n)=\{i:n \in P_i \}$; we have $1_{P_S}(n)=1$ if and only if $S \subset J(n)$. Thus \[\psi(1_{P_1}(n),\dots,1_{P_k}(n))=\sum_{S\neq\varnothing}c_S 1_{P_S}(n).\]
The Chinese remainder theorem shows each nonempty $P_S$ is a progression with difference $\operatorname{lcm}\{d_i:i \in S\}$. Finally, each $c_S 1_{P_S}$ contributes at most $2^{\lvert S \rvert}M$ terms $P_S$, and $\sum_{S}2^{\lvert S \rvert}M\leq3^kM$.
\end{proof}

\begin{proposition}
\label{2.9}
Let $\mathscr{P}=\sum_{j=1}^k \varepsilon_j 1_{P_j}$ and let $\lvert \operatorname{supp}\mathscr{P} \rvert=n$. Then $\mathscr{P}$ may be written as a progression sum consisting of $O_k(1)$ terms, each having $O_k(n+1)$ points and difference of the form $\operatorname{lcm}\{d_i:i\in S\}$ for some nonempty $S \subset\{1,\dots,k\}$, where $d_i$ is the difference of $P_i$.
\end{proposition}

\begin{proof}
We use induction on $k$. The case $k=0$ is trivial. Let $\lambda=4k$ and let $q=d_{j_{0}}$ be the least difference among the $P_j$. Apply Proposition~\ref{2.7} with $Q_0=q$ to the remaining $d_i$. Let $ a=\sum_{\mu \in\{j_{0}\}\cup E}\varepsilon_\mu1_{P_\mu} $. Each $d_\mu$ divides $Q=\operatorname{lcm}(\{q\}\cup \{d_i:i\in E\})$ and $Q/q=O_k(1)$. On each residue class $\bmod{ Q}$, each $P_\mu$ with $\mu\in\{j_{0}\}\cup E$ is a set of consecutive elements of the class, and it intersects at most $Q/d_\mu\leq Q/q$ classes. Restricted to one residue class $\bmod{Q}$, $a$ is thus a sum of at most $k$ signed indicators of progressions of difference $Q$. Therefore it changes values at most $2k$ times along the class.

Let $X$ range over the maximal progressions of difference $Q$ in a class on which $a$ is constant and nonzero, say $c_X$ where $\lvert c_X \rvert\leq k$; there are $O_k(1)$ such $X$ since $a$ vanishes outside at most $kQ/q$ classes and changes value on each such class at most $O_k(1)$ times. Thus $a$ may be written as $\sum_{X}c_X 1_X$, where each $X$ is a progression with difference $Q$. If $\lvert X \rvert=\ell$, Proposition~\ref{2.7} yields that the remaining terms, which are at most $k-1$, contain at most $(k-1)(\ell/\lambda+1)\leq\ell/4+k$ elements of $X$. At other elements of $X$, $\mathscr{P}=c_X\neq0$, so $\frac{3}{4}\ell-k\leq n$, that is, $\ell\leq \frac{4}{3}(n+k)$. So $a$ is a progression sum with $O_k(1)$ terms each with $O_k(n+1)$ points and difference $Q$.

Finally $\mathscr{P}-a$ is a sum of at most $k-1$ of the $\varepsilon_j 1_{P_j}$'s and its support has size at most $n+\lvert \operatorname{supp}a \rvert=O_k(n+1)$. Applying the induction hypothesis to it and adding the two expressions completes the proof.
\end{proof}

Recall the operators $\tau,\delta$ from Section 1; the $\delta_x$ commute. For finitely supported $a,v:\mathbb{Z}\to\mathbb{Z}$ and $x=\pm s_{1}\pm\dots\pm s_\mu$, integrality and telescoping give \begin{equation}\label{e2a}
    \lvert \operatorname{supp}a \rvert\leq \lVert a \rVert_1\leq \lVert a \rVert_2^2
\end{equation} and \begin{equation}\label{e2b}
    \lVert \delta_xv \rVert_2\leq \sum_{i}\lVert \delta_{s_i}v \rVert_2,\quad \lvert \operatorname{supp}\delta_xv \rvert\leq \sum_{i}\lvert \operatorname{supp}\delta_{s_i}v \rvert.
\end{equation}
\begin{lemma}
\label{2.10}
Let $c,\Lambda>0$. There are $C,K,k$ each depending only on $c,\Lambda$ such that the following holds for large $t$. Let $v:\mathbb{Z}\to\mathbb{Z}$ have $\lvert \operatorname{supp}v\rvert=m<\infty$ and let $S \subset\mathbb{Z}$ satisfy both $\lvert S \rvert\geq ct$ and $\lVert \delta_sv \rVert_2^2\leq\Lambda t$ for all $s\in S$.

(i) If $m>Ct$ then there is an integer $\ell\geq1$ such that $S \subset P$ for some progression $P$ with difference $\ell$ and at most $Kt$ points. Further, $n\in\mathbb{Z}$ with $\lvert n \rvert\leq t$ implies $n\ell =\pm s_{1}\pm s_{2}\pm  \dots\pm s_\mu$ with $ \mu\leq k$ and $s_i\in S$.\\
(ii) For $\alpha>0$, there is $\beta=\beta(c,\Lambda,\alpha)$ such that $m\leq \alpha t$ implies $\lVert v\rVert_2^2\leq \beta t$.
\end{lemma}
\begin{proof}
(i) Choose odd $j> 128\Lambda /c$ and suppose $m>8j\Lambda t$. For $U=\operatorname{supp}v$ and $b=\lfloor m /4\Lambda t \rfloor$, \eqref{e2a} and \eqref{e2b} give $S\subset U-U$ and $\lvert U\cap(U+x) \rvert\geq m /2$ on $b(S-S)$.

Summing the intersections gives $\lvert b(S-S) \rvert\leq2m$, where $bY$ denotes the set of sums of $b$ elements of $Y$. Put $E=S-\min S,\,\ell=\gcd E,\,M=\max E /\ell$. The image $\bar{E}$ of $E /\ell$ modulo $M$ has $\lvert S \rvert-1\geq ct /2$ points and $D=\bar{E}-\bar{E}$ generates $\mathbb{Z} /M\mathbb{Z}$. For each $y\in jD$, choose $x_y\in j((S-S)/\ell)$ with $x_y\equiv y\pmod M$. The $x_y+iM$ are distinct in $b((S-S)/\ell)$ for $0\leq i\leq b-j$, so $\lvert jD \rvert\leq2m /(b-j+1)<32\Lambda t$. If $g\notin jD$, its shortest sum from $D$ has more than $j$ terms. Translate $\bar{E}$ by the partial sums of lengths $0,2,\dots,j-1$. These translates lie in $jD$ and are disjoint, since an intersection would replace at least two consecutive terms by one element of $\bar{E}-\bar{E}=D$. Hence $\lvert jD \rvert\geq(j+1)\lvert \bar{E} \rvert /2>32\Lambda t$. Thus $jD= \mathbb{Z} /M\mathbb{Z}$ and $S \subset P=\min S+\{0,\ell,\dots,M\ell\}$ with $M+1\ll t$. For $\lvert n \rvert\leq t$, taking $y=n\bmod{M}$ gives $n=x_y+iM$ with $\lvert i \rvert\leq j+ t /M\leq j + 2 /c$. Since $M\ell\in S-S$, $n\ell$ is a signed sum of at most $2(j+\lvert i \rvert)$ elements of $S$.

(ii) For $b'= \lceil 4\alpha  /c \rceil$, $\lvert b'S \rvert\geq b'(\lceil ct \rceil-1)+1>2m$. Since $\sum_{x}\lvert \langle v,\tau_xv \rangle \rvert\leq m\lVert v \rVert_2^2$, some $x\in b'S$ gives $\lVert v \rVert_2^2\leq\lVert \delta_xv \rVert_2^2\leq b'^2\Lambda t$ by \eqref{e2b}.
\end{proof}

\begin{lemma}
\label{2.11}
Let $n\geq0$ and $c,\Lambda>0$. There is $C=C(n,c,\Lambda)$ such that the following holds for large $t$. Let $ q_{1},q_{2},\dots,q_n\geq1 $ be integers and let $a:\mathbb{Z}\to\mathbb{Z}$ be finitely supported and satisfy\footnote{The $\delta$ must not be confused with the Kronecker delta.} $\lVert \delta_{p_{1}q_{1}} \delta_{p_{2}q_{2}}\dots\delta_{p_nq_n}a\rVert_2^2\leq\Lambda t$ for all integers $0\leq p_i\leq ct$. Then there is a progression sum $\mathscr{P}$ with at most $C$ terms, each with difference $\operatorname{lcm}\{q_{i_1},\dots,q_{i_\ell}\}$ for some $q_{i_\mu}$ among the $q_i$, such that $\lVert a-\mathscr{P} \rVert_2^2\leq Ct$.
\end{lemma}
\begin{proof}
Use induction on $n$, taking $\mathscr{P}=0$ for $n=0$. Reorder so that $q=q_n$ is least and put $H=\lfloor ct \rfloor$. For $0\leq h\leq H$, write $\delta_{hq}a=\mathscr{P}_h+r_h$ by induction, with $\lVert r_h \rVert_2^2 \ll t$ and $O(1)$ terms of differences $D$, the $\operatorname{lcm}$s of nonempty subsets of $\{q_i:i<n\}$. Averaging $\tau_{hq}a,\mathscr{P}_h,r_h$ over $0\leq h<H$ gives $a=\bar{a}+U+r,\, \lVert r \rVert_2^2\ll t$. From $H\delta_q\bar{a}=\mathscr{P}_H+r_H$, \begin{equation}\label{e2e}\lVert \delta_{jq}\bar{a} \rVert_\infty\ll  (j+\sqrt{jt}) /H \quad(j\geq 1).\end{equation} Group $U=\sum_{d \in D}U_d$ by difference. For uniform $u \in[0,\omega)$ with $\omega=1 /64(1+\lvert D \rvert),$ round by $\phi_u(z)=\omega\lfloor (z+u)  /\omega\rfloor$. Call the points of $\operatorname{supp}\delta_d\phi_u(U_d)$ the \textit{changes} of $\phi_u(U_d)$. Their expected total number is at most $\omega^{-1}\sum_d \lVert\delta_dU_d \rVert_1 \ll 1$, since $\operatorname{Pr}(\phi_u(z)\neq \phi_u(z'))\leq \lvert z-z'\rvert/\omega$.

Choose $u$ with $O(1)$ changes. The maximal progressions $T_i$ of difference $d$ on which $\phi_u(U_d)$ is constant and nonzero each begin at a change, as $\phi_u(0)=0$. They give $\tilde{U}= \sum_{d}\phi_u(U_d)=\sum_{1\leq i\leq m_{0}}c_i 1_{T_i}$ with $m_{0},\lvert c_i \rvert\ll 1$ and $\lVert \tilde{U}-U \rVert_\infty\leq1 /64$. Proposition~\ref{2.7} for the $T_i$ with $Q_0=q,\,\lambda=8(m_{0}+1)$ gives $E,Q$. Put $\tilde{U}_1=\sum_{i\in E}c_i 1_{T_i}$, $\tilde{U}_2=\tilde{U}-\tilde{U}_1$, $\sigma=\bar{a}+\tilde{U}_1$. Since $Q /q\ll 1$ and the chosen differences divide $Q$, $\lvert\operatorname{supp}\delta_Q \tilde{U}_1\rvert\ll 1$. Outside $X=\{\lvert r \rvert>1 /32\}$, which has size $O(t)$, we have $\lvert a-\sigma-\tilde{U}_2 \rvert\leq3 /64$. Partition each class modulo $Q$ into blocks of $\ell=\lfloor c't \rfloor$ consecutive points, choosing $c'>0$ by \eqref{e2e} so $\bar{a}$ varies by at most $1 /32$ on two adjacent blocks.

Let $\mathcal{V}$ be the set of $O(1)$ blocks either intersecting $\operatorname{supp} \delta_Q \tilde{U}_1$ or containing $\geq \ell /2$ points of $X$. On each $W\notin\mathcal{V}$, Proposition~\ref{2.7} gives $\left\lvert  W\cap\bigcup_{i \notin E}T_i  \right\rvert\leq\ell /8+m_{0}$. Choose $x_W \in W\setminus X$ with $\tilde{U}_2(x_W)=0$ and set $b_{0}=a(x_W)$ on $W$. Then $\lvert b_{0}-\sigma \rvert<1 /8$ on $W$, and adjacent $ W_{1},W_{2}\notin\mathcal{V} $ give the same integer. Extend $b_{0}$ from the left across each $V \in\mathcal{V}$. By \eqref{e2e}, $\sigma$ varies by $O(1)$ across any $O(1)$ consecutive blocks, since they contain $O(t)$ points. Thus $\lVert b_0-\sigma \rVert_\infty\ll 1$ and the bounded steps of $b_0$, which occur only at right ends of blocks of $\mathcal{V}$, give $O(1)$ terms of difference $Q$.

Take $\mathscr{P}=b_{0}+ \lfloor \tilde{U}_2+ 1/2 \rfloor$, using Proposition~\ref{2.8} for the rounded summand. Then $\mathscr{P}=a$ outside $X\cup\bigcup_{V\in\mathcal{V}}V$, with $a-\mathscr{P}=r+O(1)$ on their $O(t)$ points.
\end{proof}

\Needspace{9\baselineskip}
\begin{lemma}
\label{2.12}
Let $n\geq1$ and $L,\Lambda,r>0$. There are $C,t_{0}$ depending only on $n,L,\Lambda,r$ such that the following holds for $ t\geq t_{0} $. Given finitely supported $a:\mathbb{Z}\to\mathbb{Z}$, let $h_{1},\dots,h_n$ be independent integer-valued random variables with $\operatorname{Pr}(h_i=x)\leq L/t$ for all $i$ and $x$, which satisfy \[\operatorname{Pr}(\lVert \delta_{h_{1}}\delta_{h_{2}}\dots\delta_{h_n} a\rVert_2^2\leq \Lambda t)\geq r. \] Then there is a $\mathscr{P}$ with at most $C$ terms such that $\lVert a-\mathscr{P} \rVert_2^2\leq Ct$.
\end{lemma}
\begin{proof}
We prove a stronger statement by induction on $n$: given also integers $q_{1},\dots,q_m\geq1$, $m\geq0$, and $c>0$, the conclusion holds, with $C,t_{0}$ depending also on $m,c$, if with probability at least $r$ \[\lVert \delta_{h_{1}}\dots\delta_{h_{n}}\delta_{p_{1}q_{1}}\dots\delta_{p_mq_m}a \rVert_2^2\leq \Lambda t\quad \text{ for all integers }0\leq p_i\leq ct.\] For $n=0$, this follows from Lemma~\ref{2.11}.

Let $n\geq1$. For $\vec{h}=(h_{2},\dots,h_n)$ and $p=(p_{1},\dots,p_m)$, put $v_{p,\vec{h}}=\delta_{h_{2}}\dots\delta_{h_n}\delta_{p_{1}q_{1}}\dots\delta_{p_mq_m}a$ and $S(\vec{h})=\{x\in\mathbb{Z}: \lVert \delta_x v_{p,\vec{h}}\rVert_2^2\leq\Lambda t \text{ for all }p \}$, and let $\mu_1$ be the law of $h_{1}$. By independence, $\mathbb{E}\mu_1(S(\vec{h}))\geq r$, so with probability at least $r /2$, we have $\mu_1(S(\vec{h}))\geq r /2$, and then $\lvert S(\vec{h}) \rvert\geq rt /2L$.

Let $M$ be the constant $C$ of Lemma~\ref{2.10} for $r /2L$ and $\Lambda$. If, with probability at least $r /4$, we have both $\mu_1(S(\vec{h}))\geq r /2$ and $\lvert \operatorname{supp}v_{p,\vec{h}} \rvert\leq Mt$ for all $p$, then Lemma~\ref{2.10}(ii) gives $\lVert v_{p,\vec{h}} \rVert_2^2 \ll t$ for all $p$ there, and the induction hypothesis applies to $h_{2},\dots,h_n$. Otherwise the event $\mathcal{G}$ that $\mu_1(S(\vec{h}))\geq r/2$ and some $v_{p,\vec{h}}$ has support larger than $Mt$ has probability at least $r /4$. On $\mathcal{G}$, Lemma~\ref{2.10}(i) gives an integer $\ell(\vec{h})\geq1$ and a progression of difference $\ell(\vec{h})$ with $O(t)$ points containing $S(\vec{h})$, such that each $h\ell(\vec{h})$ with $\lvert h \rvert\leq t$ is a sum of $O(1)$ elements of $S(\vec{h})\cup(-S(\vec{h}))$; so \eqref{e2b} gives $\lVert \delta_{h\ell(\vec{h})}v_{p,\vec{h}} \rVert_2^2\ll t$ for all $p$ and $\lvert h \rvert\leq t$.

It remains to replace $\ell(\vec{h})$ by a fixed integer. Let $\vec{h}'$ be an independent copy of $\vec{h}$. Conditionally on $\vec{h},\vec{h}'\in\mathcal{G}$, independence and the Cauchy--Schwarz inequality give \[\mathbb{E}\mu_1(S(\vec{h})\cap S(\vec{h}'))=\sum_{x}\mu_1(\{x\})\operatorname{Pr}(x \in S(\vec{h}))^2\geq (\mathbb{E}\mu_1(S(\vec{h})))^2\geq r^2 /4.\] Fix $\vec{h}'\in\mathcal{G}$ with $\mathbb{E}_{\vec{h}}\mu_1(S(\vec{h})\cap S(\vec{h}'))\geq r^2/4$ and put $\ell_0=\ell(\vec{h}')$. As $\mu_1(\{x\})\leq L/t$, with probability $\gg1$, the set $S(\vec{h})\cap S(\vec{h}')$ has $\gg t$ elements. They are congruent modulo $\operatorname{lcm}(\ell(\vec{h}),\ell_0)$ and lie in an interval of length $O(t \min (\ell(\vec{h}),\ell_0))$, so $\operatorname{lcm}(\ell(\vec{h}),\ell_0)$ divided by $\ell(\vec{h})$ and by $\ell_0$ is bounded, and $\ell(\vec{h}) /\ell_0$ takes $O(1)$ values. Hence some integer $\ell_*$ equals $\ell(\vec{h})$ with probability $\gg 1$. With $q_{m+1}=\ell_*$ and $c$ replaced by $\min(c,1)$, the induction hypothesis applies to $h_{2},\dots,h_n$, completing the proof.
\end{proof}

Recall that $\lvert D_m(x) \rvert\leq\min (m, 1/2\lVert x \rVert_\mathbb{T})$ for the Dirichlet kernel $D_m=\sum_{0\leq j\leq m-1}e(j\cdot)$, $x\notin\mathbb{Z}$ and $m\geq1$. 
\begin{lemma}
\label{2.22}
There is an absolute $C_1$ with the following property. Let $m\geq2$ and $\Gamma\geq4$. Let $\lambda_1,\dots,\lambda_m$ be real numbers with $\lambda_{j+1}-\lambda_j\geq\Gamma$ for $1\leq j<m$, let $z_{1},\dots,z_m\in\mathbb{C}$ and define $G(s)=\sum_{1\leq j\leq m}z_je(\lambda_js)$ for real $s$. Then \[\frac{1}{\log2}\int_{1}^{2}\lvert G(s) \rvert\, \frac{ds}{s}\geq \int_{0}^{1}\max(\lvert z_{1}+z_me(x)\rvert, \lvert z_{2} \rvert,\dots,\lvert z_{m-1} \rvert)\,dx- \frac{C_{1}}{\sqrt{\Gamma}}\sum_{j=1}^m\lvert z_j \rvert.\]
\end{lemma}
\begin{proof}
We may assume $\lambda_1=0$.

Put $L= \lceil \lambda_m/\sqrt{\Gamma} \rceil$ and $\sigma=\sum_{j} \lvert z_j \rvert$, and let $\phi(x)$ be the maximum in the statement. For integers $\lvert h \rvert<L$, let $\alpha_h= (L-\lvert h \rvert) /L^2$, so that $\sum_{h}\alpha_h=1$ and $\sum_{h}\alpha_h e(hy)=\lvert D_L(y) \rvert^2 /L^2$. For $1\leq i<m$, \[\begin{aligned}&\sum_{\lvert h \rvert<L}\alpha_hG\left( s+ \frac{h}{\lambda_m} \right)e\left( -\lambda_i\left( s+\frac{h}{\lambda_m} \right) \right)\\&=\sum_{j}z_je((\lambda_j-\lambda_i)s) \frac{\lvert D_L((\lambda_j-\lambda_i)/\lambda_m) \rvert^2}{L^2}.\end{aligned}\] The coefficient $\lvert D_L(\cdot) \rvert^2 /L^2$ is $1$ for $j=i$ or $(i,j)=(1,m)$; otherwise $\lVert (\lambda_j-\lambda_i)/\lambda_m\rVert_\mathbb{T}\geq\Gamma /\lambda_m$, so it is at most $1 /4\Gamma$. Taking $i=1$ and each $1<i<m$ gives $\sum_{h} \alpha_h \lvert G(s+ h /\lambda_m) \rvert\geq\phi(\lambda_m s)-\sigma / 4\Gamma$. Integrate this against $\psi(s)= 1_{[1,2]}(s) /s\log2$. As $\int_\mathbb{R}\lvert \psi(s-u) -\psi(s)\rvert\,ds\ll \lvert u \rvert$ and $\lvert h \rvert /\lambda_m< 2/\sqrt{\Gamma}$, the left-hand side becomes $\int \psi\lvert G \rvert+O(\sigma/\sqrt{\Gamma})$. Averaging over shifts of $s$ in $[0, 1 /\lambda_m]$ replaces $\int \psi(s)\phi (\lambda_m s)\,ds$ by $\int_{0}^{1}\phi$ up to $O(\sigma /\lambda_m)$, and $\lambda_m\geq\Gamma$.
\end{proof}
The following measures how far a given set is from a single progression. Lemma~\ref{2.25} and Proposition~\ref{2.27} show that our lower bound for the norm grows with this distance, which gives the extra term in Theorem~\ref{4.4}.
\begin{definition}\label{2.23}
For $A\subset\mathbb{Z}$ of size $N$, let $\rho(A)=\min_Q \lvert A\triangle Q \rvert$, taken over all progressions $Q$. For $Q=\{a+jd:0\leq j<\lvert Q \rvert\}$ and $u=\pm 1$, define the map $1_Q^u(a+jd)=u^j$ with $1_Q^u=0$ outside $Q$. For finitely supported $b:\mathbb{Z}\to\mathbb{Z}$, define \[\rho(b)=\min (\lVert b \rVert_2^2, \min_{Q,\varepsilon,u} \lVert b-\varepsilon 1_Q^u \rVert_2^2),\] taken over all $Q$ and all $\varepsilon,u\in\{-1,1\}$.
\end{definition}

\begin{lemma}
\label{2.24}
Let $m\in\mathbb{Z}^+$ and let $v:\mathbb{Z}/m\mathbb{Z}\to\mathbb{Z}$ be nonzero. For $h\in\mathbb{Z}/m\mathbb{Z}$, define $\tilde{v}(h)=\sum_{b\in\mathbb{Z}/m\mathbb{Z}}v(b)e(-bh/m)$. Then $ M=\frac{1}{m}\sum_{h\in\mathbb{Z}/m\mathbb{Z}}\lvert \tilde{v}(h) \rvert\geq1$. Furthermore if $ M<9/8$ then there are a subgroup $H\subset\mathbb{Z}/m\mathbb{Z},\, b_{0}\in\mathbb{Z}/m\mathbb{Z},\,\varepsilon\in\{-1,1\}$ and a homomorphism $\psi:H\to\{-1,1\}$ such that $v(b_{0}+y)=\varepsilon\psi(y)$ for $y\in H$, and that $v=0$ outside $b_0+H$.
\end{lemma}
\begin{proof}
Fourier inversion gives $M\geq\lVert v \rVert_\infty\geq1$. For $M<9 /8,\,v=\pm 1$ on $E=\operatorname{supp}v$.

Let $h$ be random in $\mathbb{Z} /m\mathbb{Z}$ with probability $\lvert \tilde{v}(h) \rvert/mM$, and for $b \in\mathbb{Z} /m\mathbb{Z}$, let $\zeta_b(h)=e(bh /m)\tilde{v}(h) /\lvert \tilde{v}(h) \rvert$. By Fourier inversion, $\mathbb{E}\zeta_b=v(b) /M$, so $\mathbb{E}\lvert \zeta_b-u \rvert^2=2-2uv(b) /M$ for $u=\pm1$, and in particular $\mathbb{E} \lvert \zeta_b-v(b) \rvert^2=2-2 /M$ for $b\in E$. For $a,b,c\in E$, we have $\zeta_{a+b-c}=\zeta_a\zeta_b \bar{\zeta}_c$, so by the triangle inequality, \[\mathbb{E}\lvert \zeta_{a+b-c}-v(a) v(b)v(c)\rvert^2\leq 18-18/M<2,\] which forces $v(a+b-c)=v(a)v(b)v(c)$. Take $b_{0}\in E$, $H=E-b_{0}$, $\varepsilon=v(b_{0})$ and $\psi(y)=\varepsilon v(b_{0}+y)$ for $y\in H$.
\end{proof}

\begin{lemma}
\label{2.25}
There is an absolute $\gamma>0$ such that for every $k\geq1$ and $K\geq1$, there is $C=C(K,k)$ so that the following holds. Let $m\in\mathbb{Z}^+$, $t\geq1$ and $\mathscr{P}$ consist of at most $k$ terms, each of whose differences $d$ satisfies $d\mid m$ and $ m\leq Kd$, and let $n=\lvert \operatorname{supp} \mathscr{P} \rvert$. Then \[\int_{\{\theta\in\mathbb{T}: \lVert m\theta  \rVert_{\mathbb{T}}\leq 1/2t \}} \lvert \widehat{\mathscr{P}}(\theta) \rvert\,d\theta\geq  \frac{4}{\pi^2}\log_+ \frac{n}{t}+\gamma\log_+ \frac{\rho(\mathscr{P})}{t}-C.\]
\end{lemma}
\begin{proof}
We may assume $\mathscr{P}\neq0$. The function $\mathcal{D}(\alpha_1,\alpha_2,\alpha_3)=\int_{0}^{1}\max(\lvert \alpha_1+\alpha_2e(w) \rvert,\lvert \alpha_3 \rvert)\,dw$ is jointly convex and even in each coordinate, thus nondecreasing on $[0,\infty)^3$.

Choose $\phi_*$ with $4 /\pi=\mathcal{D}(1,1,0)<\phi_*<\min(\mathcal{D}(1,1,1),\,9/2\pi)$ and set $\gamma=\phi_*/\pi-4 /\pi^2$. For $0\leq b<m$, put $v_i(b)=\mathscr{P}(mi+b)-\mathscr{P}(m(i-1)+b)$. A term with endpoints $a,c$ and difference $d$ contributes only for $mi+b \in[a,a+m) \cup(c,c+m]$, in at most $m /d\leq K$ residues. Thus $\mathcal{H}=\{i:v_i\neq0\}$ has size at most $4k$ and $W=\sum_{i,b}\lvert v_i(b) \rvert\leq2kK$. Since $\sum_{i}v_i=0$ and $\mathscr{P}\neq0$, we have $\lvert \mathcal{H} \rvert,W\geq2$.

Put $G_h(y)=\sum_{i}\tilde{v}_i(h)e(-iy)$, with $\tilde{v}_i$ as in Lemma~\ref{2.24}. Fourier expansion and $\lvert e(-by /m)-1 \rvert\leq2\pi \lvert y \rvert$ give \[\lvert (1-e(-y))\widehat{\mathscr{P}}((h+y) /m)-G_h(y) \rvert\leq 2\pi W\lvert y \rvert.\] Put $V=\{\theta:\lVert m\theta \rVert_{\mathbb{T}}\leq1 /2t\}$, $X=n /k^2K$ and \[g_h(x)=(\log2)^{-1} \int_{1}^{2}\lvert G_h(-s /x) \rvert\, ds/s.\] Integrating with $\theta=(h+y) /m$, using $\lvert 1-e(-y) \rvert\leq2\pi\lvert y \rvert$, $\lvert G_h(y) \rvert=\lvert G_{-h}(-y) \rvert$ and $\lvert y \rvert=s /x$, gives \begin{equation}\label{e2j}\int _V \lvert \widehat{\mathscr{P}} \rvert\geq  \frac{1}{\pi}\int_{[4t,X]}\mathbb{E}_h g_h(x) \,dx/x-\frac{W}{t},\end{equation} where $\mathbb{E}_h$ averages over $\mathbb{Z} /m\mathbb{Z}$. For $4t\leq x\leq X$, put \[\Gamma=\Gamma(x)=\min_{i,i'\in\mathcal{H},\,i<i'} \max(x /(i'-i),(i'-i) /x)\] and put $ \mathcal{Z}(x)=(C_{1}+2\pi)W /\sqrt{\Gamma} $ (Lemma~\ref{2.22}) and $C'=(k+1)^2k^2K$.

We prove \begin{equation}\label{e2k}\mathbb{E}_hg_h(x)+\mathcal{Z}(x)\geq  4 /\pi+(\phi_*-4 /\pi)1_{\{x<\rho(\mathscr{P}) /C'\}}.\end{equation} For $\Gamma\leq4$, $\mathcal{Z}(x)\geq2\pi>\phi_*$.

Otherwise $\lvert i-i' \rvert\leq x /\Gamma$ defines equivalence classes $\mathcal{R}$ in $\mathcal{H}$, since every larger distance is at least $\Gamma x>2x /\Gamma$. Put $v_\mathcal{R}=\sum_{i \in\mathcal{R}}v_i$ and $\mathscr{P}'(mi+b)=\sum_{\min \mathcal{R}\leq i} v_\mathcal{R}(b)$. By telescoping, $\mathscr{P}'(mi+b)=\mathscr{P}(mi+b)$ unless $i \in\bigcup_{\mathcal{R}}[\min\mathcal{R},\max \mathcal{R})$ and a term intersects residue $b$. Thus $\lvert \operatorname{supp}(\mathscr{P}-\mathscr{P}') \rvert\leq (4kx /\Gamma)kK<k^2Kx\leq n$ so $\mathscr{P}'\neq0$. List the classes $\mathcal{R}_j$ with $v_{\mathcal{R}_j}\neq0$ by increasing $i_j=\min \mathcal{R}_j$. There are $q\geq2$ since $\sum_{\mathcal{R}}v_\mathcal{R}=0$. Put $z_j=\tilde{v}_{\mathcal{R}_j}(h)$. For $1\leq s\leq2$, replacing $i$ by $\min \mathcal{R}$ in $e(is /x)$ gives $\lvert G_h(-s /x) -\sum_{j}z_je(i_js /x)\rvert\leq4\pi W /\Gamma$. Lemma~\ref{2.22} applies since $(i_{j+1}-i_j) /x\geq\Gamma$ and $\sum_{j}\lvert z_j \rvert\leq W$. Put $M_j= \mathbb{E}_h \lvert z_j \rvert\geq1$ by Lemma~\ref{2.24}. For $q\geq3$, translating the integration variable and Jensen's inequality give $\mathbb{E}_hg_h+\mathcal{Z}\geq \mathcal{D}(M_{1},M_q,M_{2})>\phi_*$. 

For $q=2,\,z_{2}=-z_{1}$ gives the lower bound $4M_{1} /\pi\geq4 /\pi$, exceeding $\phi_*$ if $M_{1}\geq9 /8$. For $q=2$, $M_{1}<9 /8$, Lemma~\ref{2.24} gives $v_{\mathcal{R}_1}(b_{0}+y')=\varepsilon\psi(y')$ for $y'\in H$ and zero outside $b_{0}+H$. Now $\mathscr{P}'(mi+b)=1_{[i_{1},i_{2})\cap\mathbb{Z}}(i)v_{\mathcal{R}_1}(b)$, so $\lvert \mathscr{P}-\mathscr{P}' \rvert\leq k+1$ and $\lVert \mathscr{P}-\mathscr{P}' \rVert_2^2<C'x$. If $ r\mathbb{Z} $ is the preimage of $H$ in $\mathbb{Z}$, then $Q=\operatorname{supp}\mathscr{P}'$ consists of the integers congruent to $b_{0}\bmod{r}$ in $[mi_1,mi_2)\cap\mathbb{Z}$. Successive values there have ratio $u=\psi(r\bmod{m})$, so $\mathscr{P}'=\pm 1_Q^u$. Thus $\rho(\mathscr{P})<C'x$ by Definition~\ref{2.23}, proving \eqref{e2k}.

Since $\Gamma(x)^{-1/2}\leq\sum_{i<i',\ i,i'\in\mathcal{H}}\min(x /(i'-i),\, (i'-i)/x)^{1/2}$ and each summand has integral $4$ against $dx/x$, we have $\int_{[4t,X]} \mathcal{Z}(x) \,dx/x\ll_{k,K}1$. As $\rho(\mathscr{P})\leq\lVert \mathscr{P} \rVert_2^2\leq k^2n$, $\rho(\mathscr{P}) /C'\leq X$. Integrating \eqref{e2k} in \eqref{e2j} proves the lemma.
\end{proof}

\begin{lemma}
\label{2.26}
Let $t\geq1$, let $V\subset\mathbb{T}$ be measurable, let $k,k'\geq1$ be integers and $ m>0 $. Then \[\int _V \min\left( m, \frac{1}{2\max(\lVert k\theta \rVert_\mathbb{T},\lVert k'\theta \rVert_\mathbb{T})} \right)\,d\theta\leq t \lvert V \rvert+2/t+ \frac{\gcd(k,k')}{\max(k,k')}\log_+ \frac{m}{t}.\]
\end{lemma}

\begin{proof}
For $x\geq1$, put $W_x=\{\theta:\max(\lVert k\theta \rVert_\mathbb{T},\lVert k'\theta \rVert_\mathbb{T})<1 /2x\}$. For coprime $k\leq k'$, write $\theta= (j+u) /k'$ on $W_x$ with $0\leq j<k',\,\lvert u \rvert<1 /2x$. For each $u$, $\lVert k\theta \rVert_\mathbb{T}<1 /2x$ allows at most $k' /x+1$ indices $j$. Restoring the $\gcd$ gives $\lvert W_x \rvert\leq x^{-2}+\gcd(k,k') /x\max(k,k')$. Integrating the level sets on $V$ gives the result.
\end{proof}

\Needspace{17\baselineskip}
The previous two lemmas together yield the following lower bound.
\begin{proposition}
\label{2.27}
For $k\geq0$, there is $C=C(k)$ such that the following holds. Let $A\subset\mathbb{Z}$ have size $N$, $ f\in L^2(\mathbb{T})$, let $\mathscr{P}$ have at most $k$ terms and let $t\geq1$ satisfy \[\lVert \widehat{1_A} -f \rVert_2^2\leq t,\ \lVert 1_A-\mathscr{P} \rVert_2^2\leq t.\]
Then \[\lVert f \rVert_1\geq  \frac{4}{\pi^2}\log_+ \frac{N}{t}+\gamma\log_+ \frac{\rho(A)}{t}-C,\] where $\gamma$ is the constant of Lemma~\ref{2.25}.
\end{proposition}
\begin{proof}
Let $c=4 /\pi^2$ and fix $\Lambda>4k^2 /c$. Since $\rho(A)\leq\max(1,N)$, we may assume $N>t$, so $\mathscr{P}\neq0$. Write $\mathscr{P}= \sum_{j\leq k'}\varepsilon_j 1_{P_j}$ with $k'\leq k$ and differences $r_j$, and call $j,j'$ linked if $\max(r_j,r_{j'})\leq\Lambda\gcd(r_j,r_{j'})$.

Take the classes $J_i$ of the equivalence relation generated by linking for which $\mathscr{P}_i=\sum_{j \in J_i}\varepsilon_j 1_{P_j}\neq0$, ordered so that $n_i=\lvert \operatorname{supp}\mathscr{P}_i \rvert$ is nonincreasing. List $J_i$ from any $j$ so that each later index is linked to an earlier one. Each new index $j''$, linked to an earlier $j'$, multiplies $q'$, the $\operatorname{lcm}$ of the differences listed so far, by $r_{j''} /\gcd(q',r_{j''})\leq r_{j''} /\gcd(r_{j'},r_{j''})\leq\Lambda$. So $q_i =\operatorname{lcm}\{r_j:j \in J_i\}\leq \Lambda^{k-1}r_j$ for every $j \in J_i$.

Let $V=\bigcup_{i}\{\theta:\lVert q_i\theta \rVert_\mathbb{T}\leq 1/2t\}$, so that $\lvert V \rvert\leq k /t$, and let $L_i=\log_+ (n_i /t)$ and $R_{1}=\log_+ (\rho(\mathscr{P}_1) /t)$. Lemma~\ref{2.25} with $m=q_i$ and $K=\Lambda^{k-1}$ gives $\sum_{i }\int_V \lvert \widehat{\mathscr{P}_i} \rvert\geq c\sum_{i}L_i+\gamma R_1-O_k(1)$. For $i<i'$, $\lvert \widehat{\mathscr{P}_{i'}} \rvert\leq kn_{i'}$ and $\lvert \widehat{1_{P_j}} (\theta)\rvert\leq1 /2\lVert r_j\theta \rVert_\mathbb{T}$. As $\min\left( x,\sum_{j}v_j \right)\leq\sum_{j}\min(x,v_j)$ for $x,v_j\geq0$, Lemma~\ref{2.26} with $m=kn_{i'}$ and $r_j,r_{j'}$ for its $k,k'$, applied to each pair $j\in J_i$, $j' \in J_{i'}$, which are not linked, gives \[\int_V\min (\lvert \widehat{\mathscr{P}_i} \rvert,\lvert \widehat{\mathscr{P}_{i'}} \rvert)\leq  \lvert J_i \rvert\lvert J_{i'} \rvert(L_{i'} /\Lambda+O_k(1)).\] Since $\left\lvert  \sum_{i}  z_i\right\rvert\geq\sum_{i}\lvert z_i \rvert-2 \sum_{i<i'} \min(\lvert z_i \rvert,\lvert z_{i'} \rvert)$ and $2k^2 /\Lambda<c /2$, \begin{equation}\label{e2n}\int _V \lvert \widehat{\mathscr{P}} \rvert\geq cL_1+\gamma R_1+ \frac{c}{2}\sum_{i\geq 2}L_i-O_k(1).\end{equation} By the Cauchy--Schwarz inequality and Parseval's identity, $\int_V \lvert f-\widehat{\mathscr{P}} \rvert\leq2\sqrt{k}$. At most $t$ points of $A$ lie outside $\bigcup_{i}\operatorname{supp} \mathscr{P}_i$, so $N\leq t+kn_1$. If $E$ attains $\rho(\mathscr{P}_1)$ in Definition~\ref{2.23}, then $\rho(A)\leq \lVert 1_A-E \rVert_2^2\ll_k t+\sum_{i\geq2}n_i+\rho(\mathscr{P}_1)$, noting that if $E=\pm 1_Q^u$, then $\lvert 1_A-E \rvert\geq\lvert 1_A-1_Q \rvert$; if $E=0$, use $\rho(A)\leq N$. Taking logarithms and using $\gamma< c/2$ in \eqref{e2n} gives the result.
\end{proof}
\begin{proposition}
\label{2.28}
For every progression $P$ with $\ell$ points, \[\lVert \widehat{1_P} \rVert_1=\frac{4}{\pi^2}\log\ell+O(1).\]
\end{proposition}
\begin{proof}
Since $\lVert \widehat{1_P} \rVert_1=\lVert D_\ell \rVert_1$, for odd $\ell$ this is~\cite[Proposition 12.23]{knapp_basic_2016}; the case of even $\ell$ is immediate.
\end{proof}

\begin{proposition}
\label{4.21}
For every integer $j$, $\lVert D_{N+j} \rVert_1-\lVert D_{N} \rVert_1\to0$ as $ N\to\infty$.
\end{proposition}

\begin{proof}
For nonzero $\theta$, put $g(\theta,\phi)=(\lvert 1-e(\phi+j\theta) \rvert-\lvert 1-e(\phi) \rvert) /\lvert 1-e(\theta) \rvert$. Then $\lvert g \rvert\leq\lvert j \rvert$ and $\int g\,d\phi=0$. The laws of $(\theta,N\theta)$ converge to Haar measure on $\mathbb{T}^2$ by character orthogonality. Since $g$ is continuous off $\theta=0$, the norm difference $\int g(\theta,N\theta)\,d\theta$ tends to zero.
\end{proof}

\subsection{Functions on $\mathbb{T}^n$}\label{Mahler}
Unless stated otherwise, $x,y,z,w,v$ are independent random variables uniform on the unit circle, and $\ell=\lvert 1-w \rvert,\,\tilde{\ell}=\lvert 1+w \rvert$. We write $\mathbb{E}$ for the expectation and, for a random variable $h$ with $\mathbb{E}\log_+ \lvert h \rvert<\infty, \, M(h)=\exp\mathbb{E}\log\lvert h \rvert$ for the Mahler measure. The pair $(\ell,\tilde{\ell})$ has the law of $(2\sin\vartheta, 2\cos\vartheta)$ for $\vartheta$ uniform on $[0,\pi /2]$. Thus \begin{equation}\label{e4d}\mathbb{E}\ell= 4 /\pi,\quad \mathbb{E}\ell^2=2.\end{equation}

\begin{definition}
\label{4.12}
For real $t,a,b\geq0$, define \[\mathcal{Y} (t;a,b)= \frac{1}{2}(t^2+a^2+b^2+\sqrt{(t^2+(a+b)^2)(t^2+(a-b)^{2})}).\]
\end{definition}

\begin{proposition}
\label{4.13}
The following hold.\\
(a) If $h,h'\geq0$ are random variables with $\mathbb{E}\log_+h$, $\mathbb{E}\log_+h'<\infty$, then $M(h+h')\geq M(h)+M(h')$.\\  (b) If $V$ is a nonzero Laurent polynomial in one of the variables, then $\log\lvert V \rvert$ is integrable and $M(V)\geq\max(\lvert \gamma_1 \rvert,\lvert \gamma_2 \rvert)$ where $\gamma_1,\gamma_2$ are the extreme nonzero coefficients. Further, if $V$ is a nonzero Laurent polynomial in several of the variables with integer coefficients then $\log\lvert V \rvert$ is integrable and $M(V)\geq1$.\\ (c) Let $t,a,b\geq0$ and $\mathcal{Y}=\mathcal{Y}(t;a,b)$. Then $M_y(t^2+\lvert a+by \rvert^2)=\mathcal{Y}$. Further, if $\mathcal{Y}>0$, then $\sqrt{\mathcal{Y}}\pm ab/\sqrt{\mathcal{Y}}= \sqrt{t^2+(a\pm b)^2}$; and for $t>0$, \[\frac{d\log\mathcal{Y}}{d\log(t^2)}= \frac{t^2}{\sqrt{(t^2+(a+b)^2)(t^2+(a-b)^2)}},\]which is nondecreasing in $t$.\\ (d) For $ a,b>0,\ M_w(a+b\ell^2)=\frac{1}{2}(a+2b+\sqrt{a^2+4ab}) $ and $\mathbb{E}_w(a+\ell^2)^{-1}=(a^2+4a)^{-1/2}$.
\end{proposition}
\begin{proof}
(a) Apply Jensen's inequality to $\log(e^{p}+e^{q})$ at $(\log h,\log h')$. If $M(h)=0$ or $M(h')=0$, use $h+h'\geq\max(h,h')$.

(b) For $V=cx^k \prod_{i}(x-\zeta_i)$, Jensen's formula gives $M(V)=\lvert c \rvert\prod_{i}\max(1,\lvert \zeta_i \rvert)$, bounding both extreme coefficients. In several variables, apply this to the leading coefficient in one variable at a time; after the last variable, it is a nonzero integer. Fubini's theorem applies to the negative part since $\log_+\lvert V \rvert$ is bounded and the leading coefficient has integrable logarithm by induction.

(c) The larger root $Y=\mathcal{Y}$ of $Y^2-(t^2+a^2+b^2)Y+a^2b^2=0$ satisfies $Y\geq ab$. For $Y>0$, \[t^2+\lvert a+by \rvert^2=Y\lvert 1+ aby /Y \rvert^2,\qquad (\sqrt{Y}\pm ab / \sqrt{Y})^2=t^2+(a\pm b)^2.\] Since $ab /Y\leq1$, Jensen's formula gives $M_y \lvert 1+ aby/Y \rvert=1$. Taking nonnegative roots in the second and adding gives $2 \sqrt{Y}= \sqrt{t^2+(a+b)^2}+\sqrt{t^2+(a-b)^2}$. Logarithmic differentiation gives the stated derivative, which is clearly nondecreasing.

(d) Use (c) with parameters $(\sqrt{a},\sqrt{b},\sqrt{b})$ and $y=-w$. Differentiate the logarithm at $b=1$ with respect to $a$.
\end{proof}
\begin{proposition}
\label{4.14}
Let $n\in\mathbb{Z}^+$ and $W$ be either the constant $1$ or $ W(x)=1-\lambda x^m $ with $\lvert \lambda \rvert=1$ and $m\in\{1,\dots,n-1\}$. Let $ W'(x)=x^n \overline{W(1/\bar{x})} $, $V$ be a polynomial of degree at most $n$, with $\sigma_0,\sigma_1$ the coefficients of the constant and $x^n$ terms respectively, and let $Q= (V-\sigma_0W-\sigma_1W')/W$. If $t>0,\,s\geq0$ and $0\leq u<1$ satisfy $r^2:=t^2-us^2>0$ and $u(r^2+(\lvert \sigma_0 \rvert+\lvert \sigma_1 \rvert)^2)\leq r^2$, then \[M_x(t^2+ \lvert V/W \rvert^2)\geq \mathcal{Y}(r;\lvert \sigma_0 \rvert,\lvert \sigma_1 \rvert)+uM_x(s^2+\lvert Q \rvert^2).\] In particular if $(\sigma_0,\sigma_1)\neq(0,0)$, then \[M_x(t^2+\lvert V/W \rvert^2)\geq \mathcal{Y}(t;\lvert \sigma_0 \rvert,\lvert \sigma_1 \rvert)+ \frac{t^2}{t^2+(\lvert \sigma_0 \rvert+\lvert \sigma_1 \rvert)^2}M_x(Q)^2.\]   
\end{proposition}
\begin{proof}
Put $\zeta = W' /W,\, K=\sigma_0+\sigma_1 \zeta$ and $\beta = u /(1-u)^2$. On the circle, $\lvert \zeta \rvert=1$ a.e. and $M(W)=1$. The hypothesis gives $ R:=r^2 /(1-u) -\beta(\lvert \sigma_0 \rvert^2+\lvert \sigma_1 \rvert^2)\geq2\beta\lvert \sigma_0\sigma_1 \rvert $, so choose $c_{1},c_{2}$ with \[c_{1}\bar{c}_2=-\beta\sigma_0 \bar{\sigma}_1,\quad \lvert c_1 \rvert^2+\lvert c _2\rvert^2=R.\] Completing the square gives \[t^2+ \lvert  V /W \rvert^2= u(s^2+ \lvert Q \rvert^2)+ (1-u)(\lvert P_1 \rvert^2+\lvert P_2 \rvert^2) /\lvert W \rvert^2\] with $P_1= W(Q+ K / (1-u))$, $P_2 =c_{1}W+c_{2}W'$, both of degrees at most $n$. For any such polynomials, where $P'(x)=x^n \overline{P(1 /\bar{x})}$, \begin{equation}\label{e4g}M_x(\lvert P_1 \rvert^2+\lvert P_2 \rvert^2)\geq  \lVert \Phi(0) \rVert^2,\quad \Phi= \begin{bmatrix} P_{1} & P_{2}' \\  P_{2} & -P_{1}' \end{bmatrix}.\end{equation} Indeed $\Phi^{\ast}\Phi= (\lvert P_{1} \rvert^2+\lvert P_{2} \rvert^2)I$ on the circle, where $I$ is the identity matrix and $\lVert\cdot\rVert$ is the operator norm. Since $\log\lVert\Phi\rVert$ is subharmonic, $M(\lVert\Phi\rVert)\geq\lVert\Phi(0)\rVert$. The trace and determinant of $(1-u)\Phi(0)\Phi^{\ast}(0)$ are respectively $r^2+\lvert \sigma_0 \rvert^2+\lvert \sigma_1 \rvert^2$ and $\lvert \sigma_0\sigma_1 \rvert^2$. Its larger eigenvalue is therefore $\mathcal{Y}(r; \lvert \sigma_0 \rvert,\lvert \sigma_1 \rvert)$.

Apply Proposition~\ref{4.13}(a) to the completed square. For the final bound, take $s=0$ and $u= t^2 /(t^2+ (\lvert \sigma_0 \rvert+\lvert \sigma_1 \rvert)^2)$.
\end{proof}

We write \[\mathcal{A}(a)=\int_{0}^{\pi/2} \frac{d\vartheta}{\sqrt{a^2+\sin^2\vartheta}}.\]
\begin{proposition}
\label{4.17}
For $0<a\leq1 /2$, let $\varpi=\log(4/a)$. Then \[\varpi-\frac{a^2}{4}(\varpi-1)\leq \mathcal{A}(a)\leq \varpi- \frac{a^2}{4}(\varpi-1)+\frac{9a^4}{64}(\varpi-\frac{7}{6}).\]
\end{proposition}
\begin{proof}
Put $D= a d/da,\,\mathcal{L}=D^2+a^2(D+1)^2$. Since \[\mathcal{L}(a^2+\sin^2\vartheta)^{-1/2}=a^2\partial_{\vartheta}(\sin\vartheta\cos\vartheta(a^2+\sin^2\vartheta)^{-3/2}),\] integration gives $\mathcal{L}\mathcal{A}=0$. Set $b_j=4^{-j}\binom{2j}{j}$, $h_j=2 \sum_{i=j+1}^{2j}i ^{-1}.$ Two solutions on $(0,1)$ are \[y_{1}=\sum_{j\geq 0}(-1)^j b^2_ja^{2j},\quad y_{2}=\sum_{j\geq 0}(-1)^jb_j^2a^{2j}(\varpi-h_j).\] Indeed, equating coefficients using $D\varpi=-1$ gives $2j b_j=(2j-1)b_{j-1}$ and $h_j-h_{j-1}= 1 /j(2j-1)$.

We may differentiate termwise since $b_j\leq1,\, h_j<2\log2$. The solutions are independent, with $y_{1}=1+o(1),\,y_{2}=\varpi+o(1)$ at zero. Substituting $u=\sin\vartheta$ and using the monotone convergence theorem, \[\lim_{a \downarrow0} (\mathcal{A}(a)-\sinh^{-1}(1 /a))=\int_{0}^{1} \frac{(1-u^2)^{- 1 /2}-1}{u}\, du= \int_{0}^{\pi /2}\tan(\vartheta /2)\,d\vartheta=\log2.\]  Hence $\mathcal{A}=\varpi+o(1)$, fixing $\mathcal{A}=y_{2}$. For $a\leq1 /2$ we have $\varpi>h_j$ and the terms decrease in modulus. Truncating after two and three terms yields the result.
\end{proof}

For $x,y\geq0$, monotonicity and Proposition~\ref{2.3}(a) give \begin{equation}\label{e2id}\int_{0}^{\infty}\lvert \log(1+ x^2 /t^2) -\log(1+ y^2 /t^2)\rvert \,dt=\pi\lvert x-y \rvert.\end{equation}
Let $n_{0}<n_{1}<\dots$ be integers and $a_{0},a_{1},\dots$ nonzero complex numbers such that for some integer $J\geq0$ and $a\neq0$, $n_{j+1}=n_j+1$ and $a_j=a$ for all $j\geq J$. Let \[S(z)=\sum_{j<J}a_jz^{n_j}+ \frac{az^{n_J}}{1-z}\qquad (z\neq1),\]
let $S_a(z)=a/(1-z)$, and for $t>0$, let $L_S(t)= \mathbb{E}_z \log(1+ \lvert S \rvert^2/t^2)$, and similarly with $L_{S_a}$. For $0<p<1$, let $t_S(p)$ be the unique (by Lemma~\ref{4.10}(i)) solution of $L_S(t_S(p))=-\log p$.
\Needspace{18\baselineskip}
\begin{lemma}
\label{4.10}
The following hold.\\
(i) $L_S$ decreases strictly and continuously from $\infty$ to $0$ on $(0,\infty)$.\\
(ii) $t_S(p)\geq\sqrt{p}\sum_{j\geq0} \lvert a_j \rvert p^j$, with equality when $S=S_a$.\\
(iii) For $ R\geq0 $, both integrals below converge absolutely, and indeed \[\int_{R}^{\infty}(L_S(t)-L_{S_a}(t))\,dt=\int_{0}^{1}\bigl((t_S(p)-R)_+-(t_{S_a}(p)-R)_+\bigr)\frac{dp}{p}.\] (iv) $\pi\mathbb{E}_z\big(\lvert S \rvert- \lvert a \rvert/\lvert 1-z \rvert\big)\geq \sum_{j\geq 0} (\lvert a_j \rvert-\lvert a \rvert)/(j+1/2)$.
\end{lemma}

\begin{proof}
(i) $S-S_a$ is a Laurent polynomial, so $\log(1+\lvert S \rvert^2)$ is integrable. The dominated and monotone convergence theorems yield the result.

(ii) Put $\sigma=\sum_{j}\lvert a_j \rvert p^j,\,t=\sqrt{p}\sigma$. Shift to $n_{0}=0$ and put $B=(1-z)S$. By the Fejér--Riesz theorem, $\lvert 1-z \rvert^2+\lvert B \rvert^2 /t^2=\lvert V \rvert^2$ with $V(0)>0$ and $V$ zero-free on the closed disc, since $B(1)=a\neq0$. Set $q=(1-z) /V=\sum_{k\geq0}q_kz^k$; Jensen's formula and the factorisation give \[L_S(t)=-2\log q_{0},\quad \lVert q \rVert_2^2+t^{-2}\lVert qS \rVert_2^2=1.\] Sum $[z^{n_i}](qS)=a_iq_{0}+\sum_{j<i}a_jq_{n_i-n_j}$ against $p^i \overline{a_i}/\lvert a_i \rvert$. The weighted left side has modulus at most $\lVert qS \rVert_2 / \sqrt{1-p^2}$.

For fixed $j$, the indices $n_i-n_j$ are distinct and positive, so the terms with $j<i$ contribute at most $\lvert a_j \rvert p^{j+1}\sqrt{(\lVert q \rVert_2^2-q_{0}^2)/(1-p^2)}$. Hence \[q_{0}\sigma \sqrt{1-p^2}\leq \lVert qS \rVert_2+p\sigma \sqrt{\lVert q \rVert_2^2-q_{0}^2}\leq \sqrt{(t^2+p^2\sigma^2)(1-q_{0}^2)}.\] Substitution gives $q_{0}^2\leq p$, and hence $L_S(t)\geq-\log p$. For $S_a$, the factorisation at $t=\lvert a \rvert\sqrt{p}/(1-p)$ is $p ^{-1} \lvert 1-pz \rvert^2$, giving equality.

(iii) By \eqref{e2id}, $\int_{0}^{\infty} \lvert L_S-L_{S_a} \rvert\,dt\leq\pi\mathbb{E}\lvert S-S_a \rvert$. Since $L_S$ decreases, $L_S(t)= \int_{0}^{1}1_{\{t<t_S(p)\}} {dp}/{p}$ and likewise for $S_a$. Integrating the difference over $t>R$, with Fubini's theorem justified by nesting and this bound, gives the result.

(iv) Take $R=0$ in (iii) and use $t_S(p)-t_{S_a}(p)\geq \sum_{j}(\lvert a_j \rvert-\lvert a \rvert)p^{j+ 1/2}$, a finite sum, from (ii). Integrating against $dp/p$ gives the weights $(j+ 1/2)^{-1}$.
\end{proof}

\section{The Inverse Theorem}
Sections 3.1 and 3.2 state and prove a technical theorem which will be the core of our proof strategies for both conjectures, namely Theorem~\ref{3.1}. Section 3.3 shows how Theorem~\ref{3.1} quickly implies Conjecture~\ref{1.2}, with the remainder of the subsection exploring some applications of our tools to further questions about the inverse conjecture, exponential sums and colourings.
\Needspace{15\baselineskip}
\subsection{Reduction to Thick Progressions}
\begin{theorem}
\label{3.1}
For each $B\geq1$, there is $\nu=\nu(B)\in \{2,3,\dots\}$ such that the following holds: let $A\subset\mathbb{Z}$ be of size $N$, $f\in L^2(\mathbb{T})$ and $ t\geq \nu$. Suppose $\lVert \widehat{1_A} -f\rVert_2^2\leq t/\nu$ and $ \mathcal{M}_\nu H_f(t)\leq B $ (Definition~\ref{2.2}). Then there is a progression sum $\mathscr{P}$ consisting of at most $\nu$ terms, each of at most $N$ points, such that \[\lVert 1_A-\mathscr{P} \rVert_2^2\leq \nu t.\]
\end{theorem}

The proof is long and technical, so we give a sketch before beginning.\footnote{For a much shorter proof of under 3 pages, see~\cite[Theorem 2.1]{alsalem_every_2026}.}
\proof[Proof Outline] Assume Theorem~\ref{3.1} fails for some $B$, and take a counterexample $ (A,f,t)=(A_\nu,f_\nu,t_\nu) $ for each $\nu$ (Lemma~\ref{3.2}) and fix some large integer $l\geq2$. From $f$, we construct a function $Y:\mathbb{T}\to\mathbb{C}$, whose support has measure $O(1 /t)$, such that for $h_{1},\dots,h_p$ and $\Pi(\theta)=\prod_{j\leq p}(1-e(h_j\theta))$, the Fourier coefficients of $\Pi Y$ approximate $w=\delta_{h_1}\dots\delta_{h_p}1_A$ in $\ell^2(\mathbb{Z})$ on the sets $I(m)$ with $\lVert w1_{I(m)}\rVert_2^2\leq2t$ (Lemmas~\ref{3.3}--\ref{3.5}). Boundedly many thick progressions $\mathscr{Q}$ of bounded rank and measure $O(1 /t)$ cover $\operatorname{supp}(Y-Y_0)$ for a remainder $Y_0$ with $\lVert\widehat{Y_0}\rVert_4^4\leq l^{-8}t$ (Definition~\ref{3.6}, Lemma~\ref{3.7}). We sort the $\mathscr{Q}$ into equivalence classes, with two being in the same class when their sumset has measure $O(1 /t)$, and write $Y_\mathcal{C}$ for the restriction of $Y$ to the set of points whose first covering progression belongs to $\mathcal{C}$; only $O(B)$ classes have $\lVert Y_\mathcal{C} \rVert_1\geq (c_{0}/\pi)\log l$ (Lemmas~\ref{3.8}--\ref{3.10}, Definition~\ref{3.11}). We choose an $h_i$ at random for each such class so that $\lVert w \rVert_2^2>t$ and $\lVert \Pi Y_\mathcal{C} \rVert_2^2\leq l^{-2}t$ for each of them, and so that for the other classes, the translates of $\widehat{Y_\mathcal{C}}$ by sums of distinct $h_i$ have pairwise inner products $o(t)$ on every $I(m)$ (Lemma~\ref{3.12}). Letting $I$ be the smallest $I(m)$ with $\lVert w1_I \rVert_2^2>t$, on $\operatorname{supp}(w1_I)$, $w$ is close in $\ell^2(\mathbb{Z})$ to the function whose value at each $n$ is that of a signed translate of largest modulus at $n$ (Lemma~\ref{3.13}). So $\lVert w1_{X_*} \rVert_2^2\gg_B t/\log l$ for a set $X_*$ on which a single translate is largest, and for large $l$, Proposition~\ref{2.15} gives $\lVert Y_\mathcal{C} \rVert_1\geq (c_{0}/\pi)\log l$ for its class (Lemma~\ref{3.14}), a contradiction that proves the result.

We now begin the proof in earnest. Suppose Theorem~\ref{3.1} fails for some $B\geq1$. Then for each integer $\nu\geq2$, we can find a triple $(A,f,t)_\nu$ satisfying the hypotheses but not the conclusion. We will consider this as a sequence, whose subsequences we will pass to without re-indexing. 
\Needspace{19\baselineskip}
\begin{lemma}\label{3.2}
The following must hold along the sequence of triples as $\nu\to\infty$:\\
(i) $t\to\infty$ and $\lVert f-\widehat{1_A}\rVert_2^2/t\to0$;\\
(ii) for $2\leq k\leq\nu$, $\mathcal{M}_{k}H_f(t)\leq B$;\\
(iii) $N>\nu t$.\\
Furthermore, suppose that for some integer $\mu$ independent of $\nu$ there are infinitely many $(A,f,t)_\nu$ for which $ \lVert 1_A-\mathscr{P}\rVert_2^2\leq\mu t $, where $\mathscr{P}$ is a progression sum with at most $\mu$ terms. Then Theorem~\ref{3.1} holds for $B$.
\end{lemma}
\begin{proof}
(i) and (ii) are trivial. (iii) holds since otherwise $\mathscr{P}=0$ satisfies the conclusion of Theorem~\ref{3.1}. For the last claim, take such a triple with $\nu\geq\mu$. Then $\lVert 1_A-\mathscr{P} \rVert_2^2\leq\mu t<N$ so $\lvert \operatorname{supp}\mathscr{P} \rvert<2N$ and Proposition~\ref{2.9} rewrites $\mathscr{P}$ with $O_\mu(1)$ terms of $O_\mu(N)$ points, which we split into terms of at most $N$ points. For large $\nu$ this contradicts the choice of $(A,f,t)_\nu$.
\end{proof}

For the remainder of this section, $l\geq2$ is a fixed integer.
\Needspace{10\baselineskip}
\begin{lemma}
\label{3.3}
There is an absolute $R>0$ with the following property. For large $t$, there are $s_+\in[l^2t,l^3t]$ and $s_-\in[l^{-3}t,l^{-2}t]$ with $H_f(s_+),H_f(s_-)\leq RB$. Let $u_{s_+}$ be as defined after Definition~\ref{2.13} and $Y=u_{s_+}\bar{f}1_{\{\lvert f \rvert\geq s_-\}}$. Then the following estimates hold. \[\begin{gathered}\lVert Y \rVert_1\leq RB\log l,\quad \lvert \operatorname{supp}Y \rvert\leq  RBl^3/t,\\ l^{-3}t/2\leq \lvert Y \rvert\leq l^3t \text{ on } \operatorname{supp}Y,\quad\lVert Y \rVert_2^2\leq M^2t,\end{gathered}\]
where $M^2=RBl^3 \log l$.
\end{lemma}

\begin{proof}
For large $t$, $\nu\geq l^3$ so Lemma~\ref{3.2}(ii) gives $ \int_{l^{-3}t}^{l^3t} H_f(s) \frac{ds}{s}\leq6B\log l $. Hence each of the two intervals contains a point where $H_f\leq6B$. Let $E=\{\lvert f \rvert\geq s_-\}$. By Proposition~\ref{2.14}(a), on $E$, $\lvert Y \rvert=(\lvert f \rvert^{-2}+s_+^{-2})^{-1/2}$, which lies between $\min(\lvert f \rvert,s_+)/\sqrt{2}$ and $\min(\lvert f \rvert,s_+)$. This gives the pointwise bounds and $\operatorname{supp}Y=E$. By Proposition~\ref{2.3}(b) and the above inequality on $\int H_f$, $\lvert E \rvert\ll B/s_-$ and $\lVert Y \rVert_1\leq s_-\lvert E \rvert+\int_{s_-}^{s_+}\lvert \{\lvert f \rvert\geq s\} \rvert\, ds\ll B\log l$. Finally, $\lVert Y \rVert_2^2\leq\lVert Y \rVert_\infty\lVert Y \rVert_1$. 
\end{proof}

Let $h_{1},\dots,h_p$ be integers, where $p\leq p'=\lfloor R\pi B/c_{0}\rfloor$ with $c_{0}$ as in Proposition~\ref{2.15}.
\begin{lemma}
\label{3.4}
Let $\Pi(\theta)=\prod_{j=1}^p (1-e(h_j\theta))$ and $w=\delta_{h_1}\dots\delta_{h_p}1_A$. Then $\lvert \Pi \rvert\leq2^p$ and $ \widehat{\Pi\varphi}=\delta_{h_1}\dots\delta_{h_p}\widehat{\varphi} $ for $\varphi\in L^2(\mathbb{T})$.
\end{lemma}
\begin{proof}
Clear.
\end{proof}

\begin{lemma}
\label{3.5}
For each $m \in\mathbb{Z}$ satisfying $\lVert w1_{I(m)} \rVert_2^2\leq2t$, we have \[\lVert (\widehat{\Pi Y}-w)1_{I(m)} \rVert_2^2\leq Cl^{-2}t+o(t),\]
where $C=C(B)$ and $o(t)$ is uniform in $m,h_1,\dots,h_p$.
\end{lemma}
\begin{proof}
Let $\varphi_1=\Pi u_{s_+}\bar{f}$ and $\varphi_2=\Pi u_{s_+} \overline{\widehat{1_A}}$. As $\lvert \Pi u_{s_+} \rvert\leq2^{p'}$, we have $\lVert \Pi Y-\varphi_1 \rVert_2^2\leq 4^{p'}\int_{\{\lvert f \rvert<s_-\}}\lvert f \rvert^2\,d\theta=O_B(l^{-2}t)$ by Proposition~\ref{2.3}(c) at $s_-$, and $\lVert \varphi_1-\varphi_2 \rVert_2^2\leq4^{p'}\lVert f-\widehat{1_A} \rVert_2^2=o(t)$ by Lemma~\ref{3.2}(i).

By Lemma~\ref{3.4}, $\varphi_2=u_{s_+}\overline{\widehat{w}}$. Let $w_m= w 1_{{I(m)}}$. Since $\widehat{u_{s_+}}(k)=0$ for $k<0$, the Fourier coefficients of $\varphi_2$ and $u_{s_+} \overline{\widehat{w_m}}$ agree on $I(m)$. Parseval's identity and Proposition~\ref{2.14}(c) give $\lVert (\widehat{\varphi_2}-w) 1_{I(m)}\rVert_2\leq\lVert (u_{s_+}-1) \overline{\widehat{w_m}}\rVert_2\leq(RB/s_+)^{1/2}\lVert w_m \rVert_1$, which is $O_B(l^{-1}\sqrt{t})$, and the result follows. 
\end{proof}
\begin{definition}
\label{3.6}
A controlled thick progression, or simply a controlled progression, is a choice of a thick progression $\mathscr{Q}$ for each triple of a subsequence $(A,f,t)_\nu$ such that $t\lvert \mathscr{Q} \rvert$ and the rank of $\mathscr{Q}$ are both bounded along $(A,f,t)_\nu$.
\end{definition}

Controlled progressions remain controlled upon passing to a subsequence and also upon replacing $\mathscr{Q}$ by $j\mathscr{Q}$ for a fixed $j\geq1$, by \eqref{e2c}. Let $c_l$ be the constant $c$ of Proposition~\ref{2.17} for $a=l^{-20}$ and $\Lambda=RBl^3$, and put $\kappa=\min(c_l/4l^6, M^{-2}l^{-4})$.

\begin{lemma}
\label{3.7}
Along a subsequence, there are an integer $n\leq M^2/\kappa$ and controlled $\mathscr{Q}_1,\dots,\mathscr{Q}_n$ such that (a)--(c) below hold, where $ Y_r=Y1_{E_r} $, $Y_{0}=Y-\sum_{1\leq r\leq n}Y_r$, and $E_r=\mathscr{Q}_r\setminus(\mathscr{Q}_1\cup\dots\cup\mathscr{Q}_{r-1})$.\\
(a) The functions $Y_0,Y_1,\dots,Y_n$ have disjoint supports and $\lvert \mathscr{Q}_r \rvert\geq\kappa l^{-6}/t$ for every $r$.\\
(b) For every controlled $\mathscr{Q}$, on any further subsequence, $\lVert Y_01_\mathscr{Q} \rVert_2^2<\kappa t$ for large $t$.\\
(c) For large $t$, $\lVert \widehat{Y_0} \rVert_4^4\leq l^{-8}t$.
\end{lemma}
\begin{proof}
Consider the pairs consisting of a subsequence and a list $\mathscr{Q}_1,\dots,\mathscr{Q}_n$ of controlled progressions along it with $\lVert Y 1_{E_r} \rVert_2^2\geq\kappa t$ for every $r$. Since the $E_r$ are disjoint and $\lVert Y \rVert_2^2\leq M^2t$, every such list has $n\leq M^2/\kappa$; choose a pair with $n$ largest. Since $\lvert Y \rvert\leq l^3t$, we have $\kappa t\leq l^6t^2\lvert \mathscr{Q}_r \rvert$ which is (a). If (b) failed for some $\mathscr{Q}$, then on the triples where it fails, $\mathscr{Q}_{n+1}=\mathscr{Q}$ would extend the list. For (c), let $E_{0}=\operatorname{supp}Y_0$ and suppose $\lVert \widehat{Y_0} \rVert_4^4>l^{-8}t$ for infinitely many triples. We have $\lVert \widehat{Y_0} \rVert_4^4=\lVert Y_0*Y_0 \rVert_2^2$, and $ \lvert Y_0 *Y_0\rvert\leq(l^3t)^21_{E_0}*1_{E_0} $, so $\lVert 1_{E_0}*1_{E_0} \rVert_2^2\geq(l^3t)^{-4}\lVert \widehat{Y_0} \rVert_4^4>l^{-20}t^{-3}$. Since $\lvert E_0 \rvert\leq RBl^3/t$, taking $a=l^{-20}$ and $\Lambda=RBl^3$ in Proposition~\ref{2.17} gives a controlled $\mathscr{Q}$ with $\lvert \mathscr{Q}\cap E_0 \rvert\geq c_l/t$. Then $\lVert Y_01_\mathscr{Q} \rVert_2^2\geq\kappa t$ contradicts (b). 
\end{proof}
We continue the proof in the next subsection.

\subsection{Heavy Classes}
\begin{lemma}
\label{3.8}
Along a subsequence, for all $r,r'\leq n$, the quantity $t\lvert \mathscr{Q}_r+\mathscr{Q}_{r'} \rvert$ converges in $[0,\infty]$.
\end{lemma}
\begin{proof}
This follows from the compactness of $[0,\infty]$.
\end{proof}
We write $r\sim r'$ if the above limit is finite. 

\begin{lemma}
\label{3.9}
$\sim$ is an equivalence relation on $\{1,\dots,n\}$, and we simply denote its equivalence classes by `classes'.
\end{lemma}
\begin{proof}
Reflexivity and symmetry are trivial. For transitivity, use Ruzsa's triangle inequality on $\mathbb{T}$: for nonempty compact $U,V,W\subset\mathbb{T}$, $\lvert U-V \rvert\lvert W \rvert\leq\lvert U-W \rvert\lvert W-V \rvert$. Indeed, for $x=u-v \in U-V$, $1_{U-W}*1_{W-V}(x)\geq\lvert u-W \rvert=\lvert W \rvert$; integrate over $U-V$. If $r\sim r'\sim r''$, take $U=\mathscr{Q}_r,V=\mathscr{Q}_{r''}$ and $W=\mathscr{Q}_{r'}$; then Lemma~\ref{3.7}(a) gives that $t\lvert \mathscr{Q}_r+\mathscr{Q}_{r''} \rvert$ is bounded.
\end{proof}
\begin{lemma}
\label{3.10}
For each class $\mathcal{C}$, the sumset $\mathscr{Q}_\mathcal{C}=\sum_{r\in\mathcal{C}}\mathscr{Q}_r$ is controlled and contains $\mathscr{Q}_r$ for every $r\in\mathcal{C}$. Furthermore, for distinct classes $\mathcal{C},\mathcal{C}'$ and fixed $j,j'\geq1$, \[\sup_{\theta\in\mathbb{T}}\lvert j \mathscr{Q}_\mathcal{C}\cap(\theta+j'\mathscr{Q}_{\mathcal{C}'})\rvert=o(1/t).\]
\end{lemma}

\begin{proof}
Clearly $\mathscr{Q}_\mathcal{C}$ contains each $\mathscr{Q}_r$ and has bounded rank. Fix $r'\in\mathcal{C}$ and write $\mathscr{Q}'=\mathscr{Q}_{r'}$. For $r\in\mathcal{C}$, take a maximal family of points $x_i\in\mathscr{Q}_r$ for which the translates $x_i+\mathscr{Q}'$ are pairwise disjoint. They lie in $\mathscr{Q}_r+\mathscr{Q}'$ so the family has $O(1)$ members, since $r\sim r'$ and $t\lvert \mathscr{Q}' \rvert\geq\kappa l^{-6}$; and by maximality the $x_i+2\mathscr{Q}'$ cover $\mathscr{Q}_r$. Thus $\mathscr{Q}_\mathcal{C}$ has measure $O(1 /t)$ and is covered by $O(1)$ translates of $2\lvert \mathcal{C} \rvert\mathscr{Q}'$.

Now let $\mathcal{C}\neq\mathcal{C}'$, $\theta\in\mathbb{T}$ and let $W=j\mathscr{Q}_\mathcal{C}\cap(\theta+j'\mathscr{Q}_{\mathcal{C}'})$. Then $\mathscr{Q}_\mathcal{C}-W\subset(j+1)\mathscr{Q}_\mathcal{C}$ and $W-(\theta+\mathscr{Q}_{\mathcal{C}'})\subset(j'+1)\mathscr{Q}_{\mathcal{C}'}$, so Ruzsa's inequality as above gives $\lvert \mathscr{Q}_\mathcal{C}+\mathscr{Q}_{\mathcal{C}'} \rvert\lvert W \rvert=O(t^{-2})$ uniformly in $\theta$. We then have $t\lvert \mathscr{Q}_\mathcal{C}+\mathscr{Q}_{\mathcal{C}'} \rvert \to\infty$, so $\lvert W \rvert=o(1 /t)$.
\end{proof}

\begin{definition}
\label{3.11}
For a class $\mathcal{C}$, let $Y_\mathcal{C}=\sum_{r\in\mathcal{C}}Y_r$. Along a subsequence, the set of classes $\mathcal{C}$ with $\lVert Y_\mathcal{C} \rVert_1\geq (c_{0}/\pi)\log l$ remains the same for every triple; its members are the \textit{heavy classes}. 
\end{definition}
We write $\mathcal{C}_1,\dots,\mathcal{C}_p$ for the heavy classes ($p\leq p'$, as $p(c_{0}/\pi)\log l\leq\lVert Y \rVert_1\leq RB\log l$).  For $T\subset\{1,\dots,p\}$, let $h_T=\sum_{i\in T}h_i$, let $\mathcal{I}$ be the set of pairs $(\mathcal{C},T)$ with $\mathcal{C}$ not heavy and for $ \sigma=(\mathcal{C},T)\in\mathcal{I} $, let $y_\sigma=\tau_{h_T}\widehat{Y_\mathcal{C}}$. Write $\varphi_\sigma=e(h_T\cdot)Y_\mathcal{C}$, so $\widehat{\varphi_\sigma}=y_\sigma$.

By Proposition~\ref{2.20} and Lemma~\ref{3.3}, for $\psi\in L^\infty(\mathbb{T})$, fixed $\varepsilon,\Gamma$ as in Proposition~\ref{2.20}, with $q$ and $C'$ the $k$ and $C$ of Proposition~\ref{2.20}, and large $t$, \begin{equation}\label{e3a}
\lvert \langle y_\sigma 1_{I(m)},\widehat{\psi}\rangle \rvert\leq M\sqrt{t}(\lVert \psi1_{q\mathscr{Q}_\mathcal{C}} \rVert_2+\sqrt{2\varepsilon} \lVert \psi \rVert_2)+C'\Gamma^{-1}RB\lVert \psi \rVert_\infty\log l.
\end{equation} 

\begin{lemma}\label{3.12}
For large $t$, there are integers $h_{1},\dots,h_p$ satisfying \[\lVert w \rVert_2^2>t,\quad \sum_{i\leq p}\lVert \Pi Y_{\mathcal{C}_i} \rVert_2^2\leq l^{-2}t,\] and for distinct $\sigma,\sigma'\in\mathcal{I}$, \[\sum_{m}\lvert y_{\sigma}(m) \rvert^2\lvert y_{\sigma'}(m) \rvert^2=o(t),\quad \sup_{m\in\mathbb{Z}}\lvert \langle y_{\sigma}1_{I(m)},y_{\sigma'} \rangle \rvert=o(t).\]
\end{lemma}

\begin{proof}
Let $\sigma=(\mathcal{C},T),\,\sigma'=(\mathcal{C}',T')$. We begin with the case that $\mathcal{C}\neq\mathcal{C}'$. Lemma~\ref{3.10} gives \[\lVert \varphi_\sigma*\varphi_{\sigma'} \rVert_{\infty}\leq l^6t^2\sup_{\theta\in\mathbb{T}}\lvert  \mathscr{Q}_\mathcal{C}\cap(\theta+\mathscr{Q}_{\mathcal{C}'})\rvert=o(t).\] Since $\lVert \varphi_\sigma*\varphi_{\sigma'} \rVert_1\leq\lVert Y \rVert_1^2=O(1)$, Parseval's identity yields $\sum_{n}\lvert y_\sigma (n)y_{\sigma'}(n)\rvert^2=o(t)$. Take $\psi=\varphi_{\sigma'}$ in \eqref{e3a}. The term $M\sqrt{t}\lVert \psi1_{q\mathscr{Q}_\mathcal{C}} \rVert_2$ is $o(t)$ by the same intersection bound with $q\mathscr{Q}_\mathcal{C}$ instead of $\mathscr{Q}_\mathcal{C}$. Divide by $t$ and let $\varepsilon\downarrow0,\,\Gamma\to\infty$. Both estimates are uniform in the shifts and in $m$. This covers $p=0$, since then $\lVert w \rVert_2^2=N>t$.

Take independent $h_i$ with the laws $\mu_i$ of Proposition~\ref{2.18} for $\mathscr{Q}_{\mathcal{C}_i}$ and $\varepsilon'=l^{-2}/4^{p'+1}M^2$, with $j=j(d,\varepsilon')$, where $d$ bounds the ranks of the $\mathscr{Q}_{\mathcal{C}_i}$. By Proposition~\ref{2.18}(a), $\operatorname{Pr}(h_i=x)=O(1/t) $ for every $x$, and $\operatorname{Pr}(\lVert w \rVert_2^2\leq t)<1/4$ eventually, since otherwise Lemma~\ref{2.12} gives progression sums $\mathscr P$ with boundedly many terms and $\lVert1_A-\mathscr{P}\rVert   _2^2=O(t)$ on a subsequence, contradicting Lemma~\ref{3.2}.

On $\mathscr{Q}_{\mathcal{C}_i}$, $\mathbb{E}\lvert 1-e(h_i\theta) \rvert^2=2(1-\widehat{\mu_i}(\theta))\leq2\varepsilon'$. Bounding the other factors by $2$ and using that the $Y_{\mathcal{C}_i}$ have disjoint supports gives \[\mathbb{E}\sum_{i}\lVert \Pi Y_{\mathcal{C}_i} \rVert_2^2\leq 4^{p'}\varepsilon' M^2t=l^{-2}t/4.\]

Fix a non-heavy $\mathcal{C}$ and $i\leq p$. For $\lvert \varphi \rvert\leq l^3t1_{\mathscr{Q}_{\mathcal{C}}}$, the kernel of the quadratic form $\mathbb{E}_{h_i} \lvert \langle e(h_i\cdot)\varphi,\psi \rangle\rvert^2$ is $\varphi(\theta)\overline{\varphi(\theta')}\widehat{\mu_i}(\theta-\theta')$. Its absolute row and column integrals are at most $\beta=l^6t^2\sup_\theta\lvert \mathscr{Q}_\mathcal{C} \cap(\theta+j\mathscr{Q}_{\mathcal{C}_i}) \rvert=o(t)$ by Lemma~\ref{3.10}. Schur's test shows that the form is $\leq\beta\lVert \psi1_{\mathscr{Q}_\mathcal{C}} \rVert_2^2$. Write $y_1=y_{(\mathcal{C},T_1)}$ and $y_2=y_{(\mathcal{C},T_2)}$. Interchanging the pair if necessary, take $i\in T_{1}\setminus T_{2}$ and fix the values of the $h_{i'}$ with $i'\neq i$. Then $y_{2}$ is fixed and the quadratic form estimate applies to $y_{1}$ with $\varphi=e(h_{T_{1}\setminus\{i\}}\cdot)Y_\mathcal{C}$. Testing against $e(n\cdot)$ gives $\mathbb{E}_{h_i}\lvert y_1(n) \rvert^2\leq\beta\lvert \mathscr{Q}_\mathcal{C} \rvert=o(1)$, and hence $\mathbb{E}_{h_i}\sum_{n}\lvert y_1(n)y_{2}(n) \rvert^2=o(t)$. For $\lambda(m)=\langle y_1 1_{I(m)}, y_{2} \rangle$, the estimate with $\widehat{\psi}=y_{2}1_{I(m)}$ gives $\mathbb{E}_{h_i}\lvert \lambda(m) \rvert^2\leq\beta M^2t$.

Fix $\upsilon>0$ and organise the integers $m$ by $\lfloor \lVert y_{2} 1_{I(m)} \rVert_2^2/\upsilon t \rfloor$. There are at most $1+M^2/\upsilon$ such sets. Within each, the Cauchy--Schwarz inequality and nesting of the $I(m)$ give $\lvert \lambda(m)-\lambda(m') \rvert\leq M\sqrt{\upsilon}t$. Taking one representative (which depends only on $y_2$ and not on $h_i$) from each set gives \[t^{-2}\mathbb{E}_{h_i}\sup_{m}\lvert \lambda(m) \rvert^2\leq 2(1+M^2/\upsilon)M^2\beta /t +2M^2 \upsilon.\] Let $t \to\infty$, then $\upsilon\downarrow0$. These bounds do not depend on the fixed values of the $h_{i'}$, so they also hold for the expectation over all the shifts.

Let $Z$ be the sum, over same-class pairs, of $t^{-1}\sum_n \lvert y_1(n)y_2(n)\rvert^2+t^{-2}\sup_m\lvert \lambda(m)\rvert^2$. Then $\mathbb{E}Z=o(1)$. By Markov's inequality, each of $Z>4\mathbb{E}Z$ and $\sum_{i} \lVert \Pi Y_{\mathcal{C}_i} \rVert_2^2>l^{-2}t$ has probability at most $1/4$. Some choice thus satisfies all the bounds. 
\end{proof}
With the $h_i$ of the above lemma, let $m_t$ be the least integer with $\lVert w 1_{I(m_t)} \rVert_2^2>t$. Put $I=I(m_t),\,X=\operatorname{supp}(w 1_I)$ and $v_\sigma=(-1)^{\lvert T \rvert}y_\sigma 1_I$ for $\sigma=(\mathcal{C},T)\in\mathcal{I}$.

\begin{lemma}
\label{3.13}
For large $l$ and large $t$, $t<\lVert w 1_I \rVert_2^2\leq2t,\,\lvert X \rvert\leq2t$ and $\mathcal{I}\neq\varnothing$. For such triples, let $\sigma_n$ be the element of $\mathcal{I}$ that maximises\footnote{In the case of ties, pick the first in some fixed total order.} $\lvert v_\sigma(n) \rvert$ for $n \in X$. For $\sigma\in\mathcal{I},$ let $X_\sigma=\{n \in X:\sigma_n=\sigma\}$ and $v_\sigma'=w 1_{X_\sigma}$. Then the following hold for some $C_B$ depending only on $B$:\\ (a) For $\sigma\in\mathcal{I}$, $\lVert v_\sigma-v'_\sigma \rVert_2^2\leq C_Bl^{-2}t+o(t)$.\\
(b) $\sum_{n \in X}\lvert w(n)-v_{\sigma_n}(n) \rvert^2\leq C_Bl^{-2}t+o(t)$.
\end{lemma}

\begin{proof}
Minimality gives $\lvert X \rvert\leq \lVert w 1_I \rVert_2^2\leq t+4^{p'}$. Put $v_{0}=\widehat{\Pi Y_0}1_I,\, U=\sum_{\sigma}v_\sigma$ and $D=U+v_0-w 1_I$. Lemma~\ref{3.5} and Parseval's identity give \[\lVert D \rVert_2\leq (Cl^{-2}t+o(t))^{1/2}+\left( \sum_{i}\lVert \Pi Y_{\mathcal{C}_i} \rVert_2^2 \right)^{1/2}\] since the $Y_{\mathcal{C}_i}$ have disjoint supports. By Lemma~\ref{3.12}, $\lVert D \rVert_2^2\ll_Bl^{-2}t+o(t)$. Also \[\lVert v_0 1_X \rVert_2^2\leq  \lvert X \rvert^{1/2}4^{p'}\lVert \widehat{Y_0} \rVert_4^2\ll _B l^{-4}t\] by Lemma~\ref{3.7}(c). Thus $\lVert (U-w) 1_X\rVert_2^2\ll_Bl^{-2}t+o(t)$, which rules out $U=0$ for large $l$ and in particular gives $\mathcal{I}\neq\varnothing$. Write $r_\sigma=v_\sigma-v_\sigma'$. For $\sigma\neq\sigma'$, Lemma~\ref{3.12} gives $\langle v_\sigma,v_{\sigma'} \rangle=o(t)$ and \[\lVert v_\sigma 1_{X_{\sigma'}} \rVert_2^2\leq \sum_{X}\lvert v_\sigma v_{\sigma'} \rvert\leq \lvert X \rvert^{1/2}\lVert v_\sigma v_{\sigma'} \rVert_2=o(t).\] As the $v'_\sigma$ have disjoint supports and norm at most $\sqrt{2t}$, the $r_\sigma$ have pairwise inner products $o(t)$ both on $X$ and globally. Hence the sum in (b) is at most $\sum_{\sigma}\lVert r_\sigma1_X \rVert_2^2= \lVert (U-w) 1_X\rVert_2^2+o(t)$. For (a), apply \eqref{e3a} to $\psi=\Pi Y_0$. Lemma~\ref{3.7}(b) gives $\lVert \psi1_{q\mathscr{Q}_\mathcal{C}} \rVert_2\leq2^{p'}\sqrt{\kappa t}$ and $M\sqrt{\kappa}\leq l^{-2}$. Letting $\varepsilon\downarrow0$ and $\Gamma\to\infty$ gives $\lvert \langle v_\sigma,v_{0} \rangle \rvert\ll_B l^{-2}t+o(t)$. The same bound holds for $\lvert \langle v'_\sigma,v_{0} \rangle \rvert$ by the estimate on $v_{0}1_X$. Since $\sum_{\sigma'}r_{\sigma'}=D-v_{0}$, \[\lVert r_\sigma \rVert_2^2\leq \lVert r_\sigma \rVert_2\lVert D \rVert_2+O_B(l^{-2}t)+o(t),\] which gives (a).
\end{proof}

\begin{lemma}\label{3.14}
For large $l$ and large $t$, there is $\sigma_*=(\mathcal{C},T)\in\mathcal{I}$ with $\lVert Y_{\mathcal{C}} \rVert_1\geq(c_{0}/\pi)\log l$.
\end{lemma}
\begin{proof}
The $\lVert v'_\sigma \rVert_2^2$ sum to $\lVert w 1_I \rVert_2^2>t$. If $\lVert Y_\mathcal{C} \rVert_1<1 /2$ and $\sigma=(\mathcal{C},T)$, then $\lvert v_\sigma \rvert<1 /2$, so $\lvert w \rvert\leq2 \lvert w-v_\sigma \rvert$ on $X_\sigma$. By Lemma~\ref{3.13}(b), the sum of $\lVert v'_\sigma \rVert_2^2$ over these pairs is at most $4C_Bl^{-2}t+o(t)<t /2$. The remaining classes number at most $2\lVert Y \rVert_1\leq2RB\log l$, with at most $2^{p'}$ pairs each. Thus some $ \sigma=(\mathcal{C},T) $ has $\lVert v'_\sigma \rVert_2^2\gg_B t/\log l$.

Apply Proposition~\ref{2.15} with $f=(-1)^{\lvert T \rvert}\varphi_\sigma,\,b=v'_\sigma,\, m=m_t$ and $\alpha=(C_B+1)l^{-2}t$; its hypothesis holds by Lemma~\ref{3.13}(a), and the ratio $\lVert v_\sigma' \rVert_2^2 /C_{0}(1+\alpha)\gg_B l^2 /\log l$ exceeds $l$ for large $l$. This gives $\lVert  Y_\mathcal{C} \rVert_1\geq (c_{0}/\pi)\log l$.
\end{proof}
However, this is exactly the definition of $\sigma_*$ having a heavy class; this contradiction completes the proof of Theorem~\ref{3.1}.

\subsection{Consequences}\label{Consequences}
\begin{theorem}[Inverse Littlewood Theorem]\label{3.15}
Let $K>0$ and $0<\eta\leq1$. There is an integer $m=m(K,\eta)\geq1$ such that the following holds. Let $A\subset\mathbb{Z}$ have size $N$, with $\lVert \widehat{1_A} \rVert_1\leq K\log N$. Then there is a progression sum $\mathscr{P}$ consisting of at most $m$ terms, each of at most $N$ points, such that \[\lvert \{n:\mathscr{P}(n)\neq1_A(n)\} \rvert\leq \lVert 1_A-\mathscr{P} \rVert_2^2\leq N^\eta.\]
\end{theorem}
\begin{proof}
Take $\mathscr{P}=0$ if $\eta=1$.

Otherwise put $B= \max(1, 6\pi K /\eta)$ and $\nu=\nu(B)$. For $N\leq \nu^{4 /\eta}$ use singletons. For larger $N$, the interval $[\log\nu,\eta\log N-\log\nu]$ has length $>(\eta/2)\log N\geq3\pi\lVert \widehat{1_A} \rVert_1 /B$. Corollary~\ref{2.5} supplies $t\in[\nu, N^\eta /\nu]$ with $\mathcal{M}_\nu H_{\widehat{1_A}}(t)\leq B$. Applying Theorem~\ref{3.1} proves the theorem at once.
\end{proof}
Theorem~\ref{3.15} is stronger than Conjecture~\ref{1.2}, which now follows at once.
\begin{corollary}
\label{3.16}
Conjecture~\ref{1.2} is true.
\end{corollary}
\begin{proof}
Apply Theorem~\ref{3.15} with $\eta=1/2$.
\end{proof}
\begin{corollary}
\label{3.17}
Let $K>0$ and $A\subset\mathbb{Z}$ have size $N$ with $\lVert \widehat{1_A} \rVert_1\leq K\log N$.\\ (a) For each $0<\eta<1$, there is a finite $A'\subset\mathbb{Z}$ with $\lvert A\triangle A' \rvert\leq N^\eta$ such that $1_{A'}$ is a progression sum with at most $ 3^{m(K,\eta)} $ terms, each of at most $N$ points.\\ (b) There is a progression $P$ of at most $N$ points with $\lvert A\cap P \rvert\geq (N-N^{1/2})/m(K,1/2)$.\\ (c) $A$ contains a subset of size at least $(N-N^{1/2})/m(K,1/2)$ and dimension $O(\log N)$ (defined below). 
\end{corollary}
Here the dimension of a set is the largest size of a subset whose subset sums are distinct. See~\cite{bloom_green_2026}.
\begin{proof}
(a) For the sum $\mathscr{P}=\sum_{i\leq m'}\varepsilon_i1_{P_i}$ of Theorem~\ref{3.15}, where $m'\leq m$, take $A'=\{\mathscr{P}\geq1\}$. Proposition~\ref{2.8} applied to $1_\mathcal{S}$, where $\mathcal{S}=\left\{x\in\{0,1\}^{m'}: \sum_{i} \varepsilon_ix_i\geq1\right\}$, expresses $1_{A'}$ as a signed sum of at most $3^{m'}\leq3^m$ indicators of intersections of the $P_i$.

(b) At $\eta=1 /2$, the positive terms cover at least $N- \sqrt{N}$ points of $A$.

(c) In the resulting $A \cap P$, where $P=a+\{0,\dots,\lvert P \rvert-1\}\cdot d$, the subset sums of an $\ell$-element subset have the form $\mu a+\nu d$ with $0\leq\mu\leq\ell,\, 0\leq\nu\leq\ell(\lvert P \rvert-1)$. Distinctness gives $2^\ell\leq(N+1)^3$.
\end{proof}
\begin{corollary}\label{3.18}
Let $K>0$ and $m=\max(2,m(K,1 /2))$. If $A\subset\mathbb{Z}$ has size $N$ and $\lVert \widehat{1_A} \rVert_1\leq K\log N$, then $A$ contains a progression of $\gg_K N^{1/m}$ points. 
\end{corollary}
\begin{proof}
Let $E=\{\mathscr{P}\neq1_A\}$ for the sum in Theorem~\ref{3.15} at $\eta=1/2$.

For large $N$, some positive term $P=\{a+jd:0\leq j<\lvert P\rvert\}$ contains at least $N /2m$ points of $A\setminus E$. For a term $P_i$ of difference $d_i$, the indices $j$ of the points $P \cap P_i$ are the $j \in J_i=\{k_i,k_i+1,\dots,k_i'\}$ in one residue class $\bmod q_i$, where $q_i= d_i /\gcd(d,d_i)$. We discard empty intersections. Put $L= \lfloor c_m N^{1/m} \rfloor,\,z=C_mL$ (with $c_m,C_m>0$ chosen below) and $D=\prod_{q_i\leq z}q_i\leq z^{m-1}$, since $q_i=1$ for $P$ itself.

Let $U$ be the set of $j$ with $a+j d \in (A\setminus E)\cap P$. We now count the $j \in U$ across three sets: $[j,j+(L-1)D]\cap\mathbb{Z}$ contains an endpoint of some $J_i$ for at most $2mLD$ values of $j$. Some $j+\ell D,\,0\leq\ell<L$, is the index of a point of $P \cap P_i$ with $q_i>z$ for at most $mL(1+ N/z)$ values of $j$. Some $a+(j+\ell D)d,\,0\leq\ell<L$, lies in $E$ for at most $L\sqrt{N}$ values of $j$. Since $m\geq2$, the total is at most $(2mC_m^{m-1}c_m^m+m /C_m+(m+1)c_m)N< N /2m$ for large $C_m$ and then small $c_m$. For any other $j \in U$, each $1_{P_i}$ is constant on the points $a+(j+\ell D)d$, so $\mathscr{P}=1$ there; as these points avoid $E$, they lie in $A$. Finally, a bounded $N$ is covered by a singleton, and this yields the result. 
\end{proof}
Corollaries~\ref{3.17}(b) and~\ref{3.18} respectively strengthen Corollaries 1.3 and 1.4 of Bloom--Green~\cite{bloom_green_2026} as well as prove the latter half of their Conjecture~6.2.

For $K>6/\pi^2$, no result of the form of Corollary~\ref{3.18} can have an exponent above $1/2$: for a prime $p$, the set $A=[p^2]\setminus p\mathbb{Z}$ provides a counterexample. Indeed Proposition~\ref{2.28} gives $\lVert \widehat{1_A} \rVert_1\leq \frac{4}{\pi^2}(\log p^2+\log p)+O(1)$ by subtracting the multiples of $p$. A progression with difference divisible by $p$ has at most $p$ points in $[p^2]$. For any other difference, $p$ consecutive points intersect $p\mathbb{Z}$.

We now apply our tools to a question of Petridis about the inverse conjecture and a question of Wooley about exponential sums.
\paragraph{Petridis's Question}
Petridis~\cite{petridis_l1_2013} asked whether the following is true.
\begin{question}[Petridis]
\label{5.1}
Is there an absolute $1/2\leq\eta<1$ and, for each $K>0$, an integer $ m_K$ such that the following holds? Let $A\subset\mathbb{Z}$ have size $N$ and let $\lVert \widehat{1_A} \rVert_1\leq K\log N$. Then there are $X\subset\mathbb{Z}$ with $\lvert X \rvert\leq\exp(\lVert \widehat{1_A} \rVert_1^\eta)$, progressions $P_{1},\dots,P_{m_K}$ and $\varepsilon_1,\dots,\varepsilon_{m_K}\in\{-1,1\}$ such that \[1_A=1_X+\sum_{i=1}^{m_K}\varepsilon_i1_{P_i}.\]
\end{question}

This is strictly stronger than Theorem~\ref{3.15} and far stronger than Conjecture~\ref{1.2}. Our answer is negative.
\begin{proposition}
\label{5.2}
Let $k\in\{2,3,\dots\}$. There are $A \subset{}\mathbb{Z}$ of arbitrarily large size $N$ with $\lVert \widehat{1_A} \rVert_1\leq{}\log{}N$ such that every progression sum $\mathscr{P}$ with at most $k$ terms satisfies $\lvert \{n:\mathscr{P}(n)\neq{}1_A(n)\} \rvert{}\geq{}N^{1 /k} /8$. In particular the $\eta{}$ of the above question does not exist.
\end{proposition}
\begin{proof}
Intervals will consist of integers in this proof. Let $h$ range over positive multiples of $\operatorname{lcm}(1,2,\dots,8k)$. Put $M=h^k$ and $A=[0,M)\cup\bigcup_{1\leq j\leq k}(2jM+[0,2h))$; it has size $N=M+2kh$. Proposition~\ref{2.28} gives \begin{equation}\label{e5a}\lVert \widehat{1_A} \rVert_1\leq \frac{8k}{\pi^2}\log h+O_k(1)\leq \log N\end{equation} for large $h$ depending only on $k$. The difference $\delta_h 1_A$ equals $\pm 1$ on $2k+2$ intervals of length $h$ separated by gaps of at least $h$. For a progression of difference $d\leq8k$, we have $d\mid h$, so its $h$-difference is supported on two intervals of length $h$. In any progression sum $\mathscr{P}$ with at most $k$ terms, these supports intersect at most $2k$ of the $2k+2$ intervals above. On each remaining interval, the differences with $d>8k$ are supported on at most $2k(1+h /8k)\leq h /2$ points. Thus \begin{equation}\label{e5b}\lvert \operatorname{supp} (1_A-\mathscr{P}) \rvert\geq  \frac{1}{2}\lvert \operatorname{supp}\delta_h (1_A-\mathscr{P})\rvert\geq h /4.\end{equation} As $h\geq{}8k$, we have $N\leq{}2h^k$, so $h /4\geq{}N^{1/k} /8$; with \eqref{e5a} and \eqref{e5b} this proves the first claim. For the second, take $K=1$ and $k=\max(2,m_{1})$: then $\lvert X \rvert{}=\lvert \operatorname{supp}(1_A-\mathscr{P}) \rvert{}\geq{}N^{1/k} /8>\exp(\log^\eta N)$ for large $h$.
\end{proof}

\paragraph{Wooley's Question}
For real $\alpha,\beta$, the Beatty set is $\mathcal{B}=\{\lfloor \alpha m+\beta \rfloor\}_{m\geq1}$. In~\cite[p.~2760]{Oberwolfach_2025} Wooley asked whether the following statement was true.
\begin{question}[Wooley]\label{5.3}
Let $\alpha,\beta,\mathcal{B}$ be as above. For every real $p\geq1$ and $ R\geq2$, does \[\int \left\lvert  \sum_{n \in\mathcal{B}\cap[1,R]}e(n\theta)  \right\rvert^p d\theta\ll_{\alpha,\beta,p} \begin{cases}\log R, & p=1,\\ R^{p-1}, & p>1\end{cases}\] hold?
\end{question}
We answer in the negative.\footnote{\cite{chen_counterexample_2026} gave a counterexample for $p=1$ and a specific choice of $\alpha$, with $\beta=-\alpha /2$. We show that the answer is negative for all irrational $\alpha>1$ and real $\beta$.}
\begin{proposition}\label{5.4}
Let $\alpha>1$ be irrational, $\beta$ real and $\mathcal{B}$ as above. Then \[\lim_{R\to\infty}\frac{1}{\log R}\int \left\lvert  \sum_{n \in\mathcal{B}\cap[1,R]}  e(n\theta)\right\rvert\,d\theta=\infty.\]
\end{proposition}
\begin{proof}
Put $\omega= 1 /\alpha$ and $A_R=\mathcal{B}\cap[1,R]$. For $n>\beta$, membership in $\mathcal{B}$ is equivalent to $\{-(n-\beta)\omega\}<\omega$, by counting integers in $[(n-\beta)\omega, (n+1-\beta)\omega)$. Weyl's equidistribution theorem gives $\lvert A_R \rvert\sim\omega R$ and \begin{equation}\label{e5c}R^{-1}\lvert \widehat{1_{A_R}}(\omega) \rvert\to\left\lvert  \int_{0}^{\omega}e(x)\,dx  \right\rvert=\frac{\sin(\pi\omega)}{\pi}>0.\end{equation} If $\lVert \widehat{1_{A_R}} \rVert_1\leq K\log R$ along $R\to\infty$, Theorem~\ref{3.15} with $2K$ and $\eta= 1/2$ gives a progression sum $\mathscr{P}$ with $O_K(1)$ terms and $\lVert 1_{A_R}-\mathscr{P} \rVert_1\leq\lVert 1_{A_R}-\mathscr{P} \rVert_2^2=O(\sqrt{R})$. Intersect each progression with $[1,R]$.

For a fixed integer $q\geq1$, those of difference $d\leq q$ have their Fourier transform at $\omega$ bounded by $\max_{1\leq d\leq q}\lvert \sin(\pi\omega d) \rvert^{-1}$, and the others have at most $1+R /q$ points. Divide by $R$ and let $R\to\infty$, then $q\to\infty$; this contradicts \eqref{e5c}.
\end{proof}
\paragraph{A Result on Colouring}
For $\chi:[N]\to\{-1,1\}$ and $X\subset[N]$, write $\chi(X)= \sum_{n \in X}\chi(n)$. Roth~\cite{roth_1964} showed there is an absolute $a>0$ such that for every $N\geq1$ and every $\chi$, some progression $P\subset[N]$ has $\lvert \chi(P) \rvert\geq aN^{1/4}$. Matoušek--Spencer~\cite{matousek_spencer_1996} showed there is an absolute $C>0$ such that for every $N$, some $\chi:[N]\to\{-1,1\}$ has $\lvert \chi(P) \rvert\leq CN^{1/4}$ for every progression $P\subset[N]$.
We extend the class of sets for which the bound holds.

Notably, the proof below requires the stronger Theorem~\ref{3.15} instead of merely Conjecture~\ref{1.2}.
\begin{proposition}
\label{5.5}
Let $N\geq1$ and let $\chi:[N]\to\{-1,1\}$ satisfy $\lvert \chi(P) \rvert\leq CN^{1/4}$ for every progression $P\subset[N]$. Then for every $K>0$ and nonempty $A\subset[N]$ with $\lVert \widehat{1_A} \rVert_1\leq K\log\lvert A \rvert$, \[\lvert \chi(A) \rvert\leq (Cm(K,1/4)+1)N^{1/4}.\] Furthermore, for $K>4/\pi^2$, the exponent $1/4$ cannot be lowered.
\end{proposition}
\begin{proof}
For $\mathscr{P}=\sum_{i}\varepsilon_i 1_{P_i}$ from Theorem~\ref{3.15} at $\eta= 1/4$, put $b=1_A-\mathscr{P}$. Then \[\lvert \chi(A) \rvert\leq \sum_{i}\lvert \chi(P_i \cap[N]) \rvert+\lVert b \rVert_1\leq Cm(K, 1 /4)N^{1/4}+\lVert b \rVert_2^2.\] Here $\lVert b \rVert_2^2\leq N^{1/4}$. Roth's discrepancy theorem gives $P$ with $\lvert P \rvert\geq\lvert \chi(P) \rvert\geq aN^{1/4}$, admissible for fixed $K> 4 /\pi^2$ as $N\to \infty$ by Proposition~\ref{2.28}.  
\end{proof}

\section{The Strong Theorem}\label{Strong}
This section studies diagrams and their application to the strong theorem. Section 4.1 proves the conjecture and its stability, then reduces the strong theorem to an estimate about diagrams. Sections 4.2 and 4.3 prove that estimate, Proposition~\ref{4.9}: Section 4.2 proves it for diagrams with simple rays and gives a first bound for wide diagrams, and Section 4.3 completes the proof by bisection.

The reader will certainly note that some of the numerical constants in this section are rather unsightly. This was deemed by the author a fair cost for excluding an appendix or companion file consisting of not less than 15 pages of computer code.

We now state the stronger form of the conjecture that we will prove.
\begin{theorem}[Strong Littlewood Theorem]
\label{4.6}
There are an absolute $\xi>0$ and an integer $N_{0}$ such that every non-progression $A\subset\mathbb{Z}$ of size $N\geq N_{0}$ satisfies \[\lVert \widehat{1_A} \rVert_1\geq  \lVert \widehat{1_{[N]}} \rVert_1+\xi.\]
\end{theorem}
The gap $\xi$ makes Theorem~\ref{4.6} stronger than the following, which is immediate.

\begin{corollary}
There is $N_{0}\geq 1$ such that every $A\subset\mathbb{Z}$ of size $N\geq N_{0}$ satisfies \[\lVert \widehat{1_A} \rVert_1\geq  \lVert \widehat{1_{[N]}} \rVert_1.\]
\end{corollary}
\begin{proof}
By Theorem~\ref{4.6}, it suffices to consider progressions. For a progression with difference $r$, $\lvert \widehat{1_A}(\theta) \rvert=\lvert \widehat{1_{[N]}}(r\theta) \rvert$, and $\theta \mapsto r\theta$ preserves measure on $\mathbb{T}$, so equality holds.
\end{proof}

\subsection{Reduction to Diagrams}\label{Diagrams}
\begin{proposition}
\label{4.2}
There is an absolute $C>0$ such that the following holds. Let $A\subset\mathbb{Z}$ have size $N$, let $ f\in L^2(\mathbb{T}) $ and let $t\geq1$ satisfy $\lVert f-\widehat{1_A} \rVert_2^2\leq t$. Then \[\lVert f \rVert_1\geq  \frac{4}{\pi^2}\log \frac{N}{t}-C\] where $4/\pi^2$ is sharp. 
\end{proposition}

\begin{proof}
Put $c= 4 /\pi^2$, $J(r)=\int_{0}^{r}H_f(s)\,ds/s$ and $t_r=2t+2\lVert f-f_r \rVert_2^2\geq \lVert f_r-\widehat{1_A} \rVert_2^2.$ We first show that if $S\geq0$ and
\begin{equation}\label{e4c}
J(r)\leq \pi\Bigl(S+c\log \frac{t_r}{t}\Bigr)\qquad (r\geq t),
\end{equation}
then there is a progression sum $\mathscr{P}$ with at most $\nu$ terms and $\lVert 1_A-\mathscr{P} \rVert_2^2\leq T=e^{1+S}\nu^4t$, for an absolute $\nu$. Let $\Theta =\sup_{r\geq t} J(r) /\left( 1+S+\log \frac{r}{t} \right)$, which is finite by Proposition~\ref{2.3}(a). With $\lambda=\log \frac{r}{t}$, Tonelli's theorem gives \[\int_{r}^{\infty}H_f(s) \frac{ds}{s^2}=\int_{r}^{\infty} \bigl(J(x)-J(r)\bigr) \frac{dx}{x^2}\leq \Theta(2+S+\lambda) /r.\] Thus $t_r /t\ll (1+\Theta)e^{\lambda}(2+S+\lambda)$ by Lemma~\ref{4.1}. Substitution in \eqref{e4c} and division by $1+S+\lambda$ give $\Theta\ll 1+ \log(1+\Theta)$ upon taking the supremum. Hence $\Theta\leq L$ for an absolute $L\geq1$.

Take $B=7L,\,\nu=\nu(B)$. The interval $\left[ \log \nu t,\log \frac{T}{\nu} \right]$ has length $1+S+2\log\nu>3J(T) /B$. Corollary~\ref{2.5} for $H_f 1_{[t,T]}$ gives $t_* \in[\nu t, T /\nu]$ with $\mathcal{M}_\nu H_f(t_*)\leq B$. Theorem~\ref{3.1} now gives $\mathscr{P}$ with $\lVert 1_A-\mathscr{P} \rVert_2^2\leq\nu t_*\leq T$. Set $D=K_\nu+c\log(e\nu^4)$, where $K_\nu$ is the constant of Proposition~\ref{2.27} for $k=\nu$. Suppose the proposition fails with $C=D$. Among its counterexamples, choose one with $N /t$ less than twice the infimum (which is at least $e^{D /c}$). Since $t_r\geq2t$, the proposition holds for $(A,f_r,t_r)$. Subtracting its lower bound from the counterexample inequality gives \eqref{e4c} with $S=0$ by Lemma~\ref{4.1}. For this $\mathscr{P}$, Proposition~\ref{2.27} gives $\lVert f \rVert_1\geq c\log(N /T)-K_\nu=c\log(N /t)-D$.
\end{proof}

\begin{corollary}
\label{4.3}
Conjecture~\ref{1.1} is true.
\end{corollary}
\begin{proof}
Take $f=\widehat{1_A}$ and $t=1$.
\end{proof}

For $N,t\geq1$, \[\inf_{A,f} \lVert f \rVert_1= \frac{4}{\pi^2}\log_+ \frac{N}{t}+O(1)\] where the infimum is taken over all $A\subset\mathbb{Z}$ of size $N$ and $f\in L^2(\mathbb{T})$ with $\lVert f-\widehat{1_A} \rVert_2^2\leq t$. Proposition~\ref{4.2} gives the lower bound. Take $f=0$ if $t\geq N$. Otherwise let $A= [N],\,h=\lfloor t \rfloor$ and $f=h^{-1} \sum_{j=0}^{h-1} \widehat{\tau_j 1_A}$. Convexity gives $\lVert f -\widehat{1_A}\rVert_2^2\leq h^{-1} \sum_{j=0}^{h-1} 2j<t$. For $x=\lVert \theta \rVert_{\mathbb{T}}$, $\lvert f \rvert= \lvert D_ND_h \rvert /h\leq \min(\lvert D_N \rvert, 1 /4hx^2)$. For $b=\min (1 /h, 1 /2)$, \[\lVert f \rVert_1\leq 2 \int_{0}^{b} \lvert D_N \rvert\,d\theta+O(1)= \frac{2}{\pi}\int_{0}^{Nb}\lvert \sin \pi y \rvert \frac{dy}{y}+O(1)= \frac{4}{\pi^2}\log(N /t)+O(1).\]

\begin{theorem}
\label{4.4}
There are absolute $c_*,C_*>0$ such that the following holds. Let $A\subset\mathbb{Z}$ have size $N$, $f\in L^2(\mathbb{T})$, and let $t\geq1$ satisfy $\lVert f-\widehat{1_A} \rVert_2^2\leq t$. Then \[\lVert f \rVert_1\geq  \frac{4}{\pi^2}\log \frac{N}{t}+ c_* \log(1+ {\rho(A)}/{t})-C_*, \] where $\rho(A)$ is as in Definition~\ref{2.23}. 
\end{theorem}

\begin{proof}
With the notation of Proposition~\ref{4.2}, put $S=\lVert f \rVert_1-c\log(N/t)+C\geq0$. Applying that proposition to $f_r$ gives \eqref{e4c} by Lemma~\ref{4.1}. For the $\mathscr{P}$ of that proof, with $\lVert 1_A-\mathscr{P} \rVert_2^2\leq T=e^{1+S}\nu^4t$, Proposition~\ref{2.27} gives \[\gamma\log_+ \frac{\rho(A)}{T}\leq S+c\log \frac{T}{t}+ K_\nu-C\ll 1+S.\] Hence $\log(1+\rho(A)/t)\leq\log2+\log(T /t)+\log_+ (\rho(A) /T)\ll1+S$.
\end{proof}

\begin{corollary}
\label{4.5}
There is an absolute $C$ such that if $A\subset\mathbb{Z}$ has size $N$, $w\geq0$ and $\lVert \widehat{1_A} \rVert_1\leq\lVert \widehat{1_{[N]}} \rVert_1+w$, then some progression $P$ of at most $N$ points satisfies $\lvert A\triangle P \rvert\leq Ce^{Cw}$.
\end{corollary}

\begin{proof}
Theorem~\ref{4.4} (at $t=1,\,f=\widehat{1_A}$) and Proposition~\ref{2.28} give $\log(1+ \rho(A))\ll 1+w$. Let $Q$ be a progression with $\lvert  A\triangle Q \rvert=\rho(A)$, and let $P$ consist of its first $\min(N,\lvert Q \rvert)$ points. This removes $(\lvert Q \rvert-N)_+\leq\rho(A)$ points, giving $\lvert A\triangle P \rvert\leq2 \rho(A)$.
\end{proof}

For integers $M\geq L\geq2$, the set $A=\{0,1,\dots,M-1\}\cup\{2M,2M+1,\dots,2M+L-1\}$ has size $N=M+L$, satisfies $\lfloor L/2 \rfloor\leq\rho(A)\leq L$, and has $\lVert \widehat{1_A} \rVert_1\leq \frac{4}{\pi^2}(\log N+\log L)+O(1)$. Hence if $\lambda$ satisfies \[\lVert \widehat{1_A} \rVert_1\geq  \frac{4}{\pi^2}\log N+\lambda\log(1+\rho(A))-O(1)\] for every nonempty finite $A\subset\mathbb{Z}$, then $\lambda\leq4/\pi^2$. In particular, $c_*\leq4/\pi^2$ in the above theorem. Likewise, $Ce^{Cw}$ in the above corollary cannot be replaced by any $F(w)$ with $\log F(w)=o(w)$. The set $\{0,1,\dots,M-1\}$ gives $\rho(A)\leq L$. A progression of difference at least $2$ misses at least $\lfloor M /2 \rfloor$ of the points of $ \{0,\dots,M-1\} $. A progression of difference $1$ is disjoint from $\{0,\dots,M-1\}$ or from $\{2M,2M+1,\dots,2M+L-1\}$, or it contains the gap of length $M$. The norm bound follows by summing the two bounds of Proposition~\ref{2.28}. Taking $M=L\to\infty$ gives $\rho(A)\gg L$ and the hypothesis of Corollary~\ref{4.5} holds with $w= \frac{4}{\pi^2}\log L+O(1)$; both assertions now follow.

By Corollary~\ref{4.5}, Theorem~\ref{4.6} reduces to a statement about sets that differ from a progression in boundedly many points. In the proof of Theorem~\ref{4.6}, the Fourier transforms of such sets, after translation, have a subsequential limit in law whose terms in $z$ and $w$, the limits of $e(-r\theta)$ and $e(-Lr\theta)$ for the progression's difference $r$ and length $L$, sum to a diagram, defined as follows.

\begin{definition}
\label{4.7}
A \textit{ray} is a function $\alpha:\mathbb{Z}\to\{0,1\}$ with $\alpha(k)=0$ for sufficiently small $k$ and $\alpha(k)=1$ for sufficiently large $k$. $\alpha$ is \textit{simple} if, for some $b \in\mathbb{Z}$, $\alpha(k)=1$ precisely when $k\geq b$.
\end{definition}

We identify $\alpha$ with the map \[\alpha(z)= \frac{1}{1-z}\sum_{k \in\mathbb{Z}}(\alpha(k)-\alpha(k-1))z^k\qquad (z\neq1).\]
\begin{definition}
\label{4.8}
A \textit{diagram} is a map \[G(z,w)=\alpha(z)-w\beta(z)+\sum_{(k,m)\in X}z^kw^m\]
where $\alpha,\beta$ are rays, the \textit{rays} of $G$, and $X$ is a finite subset of $\mathbb{Z}\times(\mathbb{Z}\setminus\{0,1\})$.
\end{definition}

Let $\Psi(z,w)= (1-w)/(1-z)$. An \textit{interval diagram}, or \textit{interval} for short, is a diagram $z^a\Psi(z,z^bw)$ with $a,b\in\mathbb{Z}$. For a diagram $G$, let $\mathcal{E}(G)= \mathbb{E}(\lvert G \rvert-\lvert \Psi \rvert)$.
Write $G_{k,m}=[z^kw^m]G$ in the Laurent expansion for $0<\lvert z \rvert<1$. We call $k\mapsto G_{k,m}$ the $m$-th \textit{row} of $G$, and the numbers $G_{k,m}-G_{k-1,m}$ are the coefficients of $(1-z)G$. The rows of $G$ are $\alpha,-\beta$ at $m=0,1$ and $1_{X_m}$ elsewhere, where $X_m=\{k:(k,m)\in X\}$. Since $\sum_{k} (\alpha(k)-\alpha(k-1))=1$ and likewise for $\beta$, $G-\Psi$ is a Laurent polynomial and $\lvert G \rvert-\lvert \Psi \rvert$ is bounded. The following preserve the law of $\lvert G \rvert$: translation $z^aG$, shear $G(z,z^bw)$ and reflection $z^{-1}wG(z^{-1},w^{-1})$. Reflection fixes $\Psi$, sends $(k,m)\in X$ to $(-1-k,1-m)$ and replaces the rays by $1-\beta(-1-k)$ and $1-\alpha(-1-k)$.
\begin{proposition}
\label{4.9}
Every $G$ has $\mathcal{E}(G)\geq0$, with equality exactly when $G$ is an interval. Further, $ \inf_{H}\mathcal{E}(H)>0 $ where the infimum is taken over non-interval diagrams $H$.
\end{proposition}
\begin{lemma}\label{diagM}
Every diagram $G$ has $M(G)\geq1$.
\end{lemma}
\begin{proof}
Apply Proposition~\ref{4.13}(b) to $(1-z)G$, a nonzero integer Laurent polynomial, and use $M(1-z)=1$.
\end{proof}

For $t>0$, let $L_G(t)=\mathbb{E}\log(1+ \lvert G \rvert^2/t^2)$ and let $\mathcal{T}(G)=\int_1^{\infty}(L_G(t)-L_\Psi(t))\,dt$.
By \eqref{e2id}, Fubini's theorem gives \begin{equation}\label{e4e}\pi\mathcal{E}(G)=\int_{0}^{\infty} \bigl(L_G(t)-L_\Psi(t)\bigr)\,dt\end{equation} with absolute convergence. In particular all three operations preserve $\mathcal{E}$ and $\mathcal{T}$.

\begin{proof}
[Proof of Theorem~\ref{4.6}]
Suppose there are non-progressions $ A_\nu $ of sizes $ N_\nu\to\infty $ with $\lVert \widehat{1_{A_\nu}} \rVert_1<\lVert D_{N_\nu} \rVert_1+ 1 /\nu$. By Corollary~\ref{4.5}, after translation and passage to a subsequence, we have, with $P_\nu=\{0,1,\dots,L_\nu-1\}\cdot r_\nu$,  \[1_{A_\nu}= 1_{P_\nu}+\sum_{1\leq j\leq h}\varepsilon_j 1_{\{n_{\nu,j}\}},\] where $r_\nu>0$, the $n_{\nu,j}$ are distinct and the $\varepsilon_j$ are fixed. Thus $N_\nu-L_\nu=\sum_{j}\varepsilon_j$ is fixed. Put $u_\nu=(r_\nu, L_\nu r_\nu,n_{\nu,1},\dots,n_{\nu,h})$. Pass to a subsequence diagonally so that every relation $cu_\nu=0$, where $c\in\mathbb{Z}^{h+2}$, either eventually holds or eventually fails.

Let $\mathcal{W}$ be the lattice of eventual relations. Since $qc\in\mathcal{W}$ with $q$ nonzero implies $c\in\mathcal{W}$, the annihilator $\mathcal{K}\subset\mathbb{T}^{h+2}$ of $\mathcal{W}$ is a torus by the elementary divisor theorem. The laws of $u_\nu\theta$ converge to Haar measure on $\mathcal{K}$ by convergence of their Fourier coefficients to $1_\mathcal{W}$. Denote the coordinate characters by $z,w,\chi_1,\dots,\chi_h$. Since $L_\nu\to\infty$, we have that $z,w$ are independent and uniform on the unit circle. The $\chi_j$ are distinct, and $\chi_j=z^kw^m$ if and only if $n_{\nu,j}=(k+mL_\nu)r_\nu$ eventually.

Put $\Xi=\sum_{j}\varepsilon_j\chi_j$. Since $\lvert \Psi+\Xi \rvert-\lvert \Psi \rvert$ is bounded and continuous off $z=1$, Proposition~\ref{4.21} gives \begin{equation}\label{e4p}\int_\mathcal{K} (\lvert \Psi+\Xi \rvert-\lvert \Psi \rvert)=\lim_{\nu} (\lVert \widehat{1_{A_\nu}} \rVert_1- \lVert D_{N_\nu} \rVert_1)\leq 0.\end{equation} Let $\Xi_R$ sum the terms with characters in $\langle z,w \rangle$ and put $\Xi'=\Xi-\Xi_R$. For $\chi_j=z^kw^m$, the sign is negative precisely when $0\leq k+mL_\nu<L_\nu$ eventually, that is, when $m=0$ and $k\geq0$ or when $m=1$ and $k<0$. Thus $G=\Psi+\Xi_R$ is a diagram. By orthogonality $\mathbb{E}(\Xi'\mid z,w)=0$. Conditional Jensen's inequality for the modulus and \eqref{e4p} give $\mathcal{E}(G)\leq0$. Proposition~\ref{4.9} forces equality and $G=z^a(1-w')/(1-z)$ with $w'=z^bw$ for integers $a,b$. Hence $\mathbb{E}(\lvert G+\Xi' \rvert \mid z,w)=\lvert G \rvert$ a.e.

For each nontrivial coset of $\langle z,w \rangle$ occurring in $\Xi'$, choose a representative $\phi$. By orthogonality, the conditional Fourier coefficient $P= \mathbb{E}(\bar{\phi}\Xi'\mid z,w')$ is a nonzero integer Laurent polynomial in $z,w'$ and satisfies $\lvert P \rvert\leq\mathbb{E}(\lvert G+\Xi' \rvert\mid z,w')=\lvert G \rvert$ since $\mathbb{E}(\bar{\phi}\mid z,w')=0$. Hence $\lvert (1-z) P\rvert\leq\lvert 1-w' \rvert$ everywhere on $\mathbb{T}^2$. By Parseval's identity, the squared coefficients of $(1-z)P$ sum to at most $2$. Its vanishing at $z=1$ forces two opposite unit coefficients with the same $w'$-degree and distinct $z$-degrees. This contradicts vanishing at $w'=1$. Thus $\Xi'=0$. For all large $\nu$, substitute $z=X^{r_\nu}$ and $w=X^{L_\nu r_\nu}$ in $(1-z)(\Psi+\Xi_R)=z^a(1-z^bw)$. The character relations give \[(1-X^{r_\nu})\sum_{n \in A_\nu}X^n=X^{ar_\nu}(1-X^{(L_\nu+b)r_\nu}),\] so $A_\nu$ is a progression; this completes the proof.
\end{proof}

\subsection{Simple Rays and Wide Diagrams}\label{Simple}
\begin{lemma}
\label{4.11}
Every diagram $G$ with simple rays satisfies $\mathcal{T}(G)\geq-1/14$. Furthermore, $ \inf_{H} \mathcal{E}(H)>0 $ where $H$ ranges over the non-intervals with simple rays.
\end{lemma}
\begin{proof}
Interval diagrams have $\mathcal{T}=\mathcal{E}=0$. Otherwise translation, shear and (possibly) reflection give $G=\Psi+\sum_{X}z^kw^m$ with some $k<0$. For a.e. $w$, the successive nonzero coefficients $a_j$ of powers of $z$ are sums of distinct $w^m$ for $z^k$ with $k<0$, and $1-w$ plus such a sum for $k\geq0$. A coefficient that is a nonzero Laurent polynomial in $w$ vanishes for only finitely many $w$.

For large $k$, the coefficient of $z^k$ is $a=1-w$, so Lemma~\ref{4.10} applies. Put $\psi=1- \ell/2$; direct integration gives $\widehat{\psi}(0)=1- 2 /\pi,\, \widehat{\psi}(k)= 2 /\pi(4k^2-1)$ for nonzero $k$, and $\mathbb{E}\psi\ell=4 /\pi-1$. We claim \begin{equation}\label{e4f}\mathbb{E}\psi(\lvert a_j \rvert-\ell)\geq 0,\quad \mathbb{E}\psi(\lvert a_{0} \rvert-\ell)\geq 2 -6 /\pi.\end{equation} For a sum of distinct monomials $w^m$, testing against any one of them gives $\mathbb{E}\psi\lvert a_j \rvert\geq\widehat{\psi}(0)$ by positivity of the coefficients of $\psi$; this includes $a_{0}$. For $1-w$, equality holds in the first bound. For $1-w+\sum_{m \in Y}w^m$, a term with $\lvert m-1 \rvert\geq2$ gives $\mathbb{E}\psi\lvert a_j \rvert\geq\widehat{\psi}(0)-\widehat{\psi}(2)>\mathbb{E}\psi\ell$. The sole remaining case $Y=\{2\}$ gives $\lvert a_j \rvert=\lvert 1-\ell^2 \rvert$. Integrating over $\vartheta$ and splitting at $\vartheta=\pi /6$ gives $\mathbb{E}\psi(\lvert 1-\ell^2 \rvert-\ell)= 4/3 - (2 /3+2 \sqrt{3}) /\pi>0$. Since $\mathbb{E}_w(1-\bar{w})G=2 /(1-z)$, we have $\mathbb{E}_w \ell\lvert G \rvert\geq2 /\lvert 1-z \rvert=\mathbb{E}_w \ell\lvert \Psi \rvert$. Thus Lemma~\ref{4.10}(iv) and \eqref{e4f} give \[\pi\mathcal{E}(G)\geq \pi\mathbb{E}\psi(\lvert G \rvert-\lvert \Psi \rvert)\geq\sum_{j} \frac{\mathbb{E}\psi(\lvert a_j \rvert-\ell)}{j+ 1/2}\geq 2(2-6 /\pi).\] For $\mathcal{T}(G)$, set $q= \sqrt{p}/(1-p)$ and $\mathcal{F}(x)=\int_{0}^{1}\min(1,xq)\,dp/p$. We have $xq=1$ at $\sqrt{p}=r_x=(\sqrt{x^2+4}-x) /2$. Thus $\mathcal{F}'(x)= \log \frac{1+r_x}{1-r_x}=\sinh^{-1}(2 /x)$ and $\mathcal{F}''(x)= - 2 /x\sqrt{x^2+4}\geq-1 /x$. Consequently, \[\varkappa_s(x):=\mathcal{F}(s)+(x-s)\mathcal{F}'(s)-\mathcal{F}(x)\leq x\log \frac{x}{s}-x+s.\] Multiply Lemma~\ref{4.10}(iii) at $R=1$ by $\psi$ and take $\mathbb{E}_w$. By (ii) and the supporting line of $u\mapsto(u-1)_+$ at $u=q$, the integrand in $p$ is at least \[1_{\{q>1\}}\sum_{j} (\lvert a_j \rvert-\ell)p^{j+1/2}+(q-1)_++1_{\{q>1\}}(\ell-1)q-(\ell q-1)_+.\] The last three terms integrate against $dp /p$ to $\mathcal{F}(\ell)-\mathcal{F}(1)+ (1-\ell)\mathcal{F}'(1)$. By \eqref{e4f}, the $\psi$-weighted integral of the sum is at least $2(1-r_{1})(2-6 /\pi)$.

For the term of $\mathcal{T}(G)$ weighted by $\ell /2=1-\psi$, put $\zeta(x)=\int_{1}^{\infty}\log(1+x^2 /t^2)\,dt$. $\zeta(\lvert \cdot\rvert)$ is clearly convex and Lipschitz. Under the probability density $\pi \ell /4$ in $w$, $(1-\bar{w})G /\ell$ has mean $\pi /(2-2z)$. Jensen's inequality gives $\mathbb{E}_w(\ell /2)\zeta(\lvert G \rvert)\geq \frac{2}{\pi}\zeta(\pi /2\lvert 1-z \rvert)$. Subtract $\mathbb{E}_w(\ell /2)\zeta(\lvert \Psi \rvert)$ before averaging in $z$. In $\zeta(x)=\pi x-\int_{0}^{1}\log(1+x^2 /t^2)\,dt$, the linear parts cancel by \eqref{e4d}. For $b>0$, $\mathbb{E}_z\int_{0}^{1}\log(1+b^2 /(\lvert 1-z \rvert^2 t^2))\,dt=\int_{0}^{1}L_{S_b}\,dt=\mathcal{F}(b),$ by the identity in the proof of Lemma~\ref{4.10}(iii) and $t_{S_b}(p)=bq$. Thus this term is at least $\mathbb{E}(\ell /2)\mathcal{F}(\ell)-\frac{2}{\pi}\mathcal{F}\left( \pi/2 \right)=-\mathbb{E}(\ell /2)\varkappa_{\pi/2}(\ell)$. By \eqref{e4d}, $\mathbb{E}\psi \varkappa_1(\ell)+\mathbb{E}(\ell /2)\varkappa_{\pi/2}(\ell)$ is at most $\mathbb{E}(\ell\log\ell)-\log \frac{\pi}{2}+2-6 /\pi$. Substituting $u=\cos\vartheta$ gives $\mathbb{E}\ell\log\ell= \frac{4}{\pi}\int_{0}^{1}\log(2\sqrt{1-u^2})\,du=\frac{4}{\pi}(\log4-1)$. Hence \[\mathcal{T}(G)\geq \log \frac{\pi}{2}- \frac{4}{\pi}(\log4-1) - (\sqrt{5}-2)(2-6 /\pi)>- \frac{1}{14}.\]
\end{proof}
Lemma~\ref{4.11} suffices for diagrams with simple rays. However, every other diagram is wide in the following sense, which is what the bisection of Section 4.3 needs.
\begin{definition}
\label{4.15}
The \textit{Newton polygon} of a diagram $G$ is the convex hull in $\mathbb{R}^2$ of the points $(k,m)$ for which the coefficient of $z^kw^m$ in the Laurent polynomial $(1-z)G$ is nonzero. A diagram $G$ is \textit{wide} if its Newton polygon has nonempty interior and intersects some horizontal line in a segment of length $>1$.
\end{definition}
A ray that is not simple changes value at three or more $k$, so the Newton polygon intersects its row in a segment of length at least 2; the other ray changes value in the other row. Thus $G$ is wide.
\begin{proposition}
\label{4.16}
Let $G$ be wide. There are Laurent polynomials $\sigma_0,\sigma_1$ in $v$, with coefficients in $\{-1,0,1\}$ and at least one of them with at least two terms, and a diagram $G'$ with the following properties, where $a=\lvert \sigma_0(v) \rvert,\,b=\lvert \sigma_1(v) \rvert$ and $ \phi(v,y)=\sigma_0(v)+y\sigma_1(v)$.\\ (a) If $t>0,\,s\geq0$ and $u$ is a measurable function of $v$ with $0\leq u<1,\,r^2:=t^2-us^2>0$ and $u(r^2+(a+b)^2)\leq r^2$ a.e., then \[M(t^2+\lvert G \rvert^2)\geq M_v\mathcal{Y}(r;a,b)+M_v(u)M(s^2+\lvert G' \rvert^2).\] (b) Either $(a,b)$ or $(b,a)$ has the law of an element of $ E=\{(\ell,1),(\ell,\ell),(\ell,\tilde{\ell})\} $, or there is $(a',b')\in E$ such that for all $t>0$, \[M(t^2+\lvert \phi \rvert^2)\geq  M_w\mathcal{Y}(t;a',b')+M_w\left( \frac{t^2}{t^2+(a'+b')^2} \right).\] (c) With $E$ as above, there is $(a',b')\in E$ such that \[M(G)^2\geq\exp(2\mathbb{E}_w \log\max(a',b')),\] and for all $t>0$, \[M(t^2+\lvert G \rvert^2)\geq M_w \mathcal{Y}(t;a',b')+M_w\left(  \frac{t^2}{t^2+(a'+b')^2} \right).\] 
\end{proposition}
\begin{proof}
Choose a primitive integer normal vector $(p_{1},p_{2})$, where $p_{1}>0$, to a nonhorizontal edge and complete it by $(q_{1},q_{2})$ to a unimodular matrix. Use torus coordinates $z=x^{p_{1}}v^{q_{1}},\,w=x^{p_{2}}v^{q_{2}}$. Write $n_\pm$ for the extremes of $p_{1}k+p_{2}m$ on the polygon. A horizontal segment of length $>1$ in the polygon gives $n=n_+-n_->p_1$. The extreme coefficients $\sigma_0,\sigma_1$ of $V=x^{-n_-}(1-z)G$ in degrees $0,n$ consist of the terms of $(1-z)G$ on the supporting lines $p_{1}k+p_{2}m= n_\pm$. By unimodularity, distinct terms get distinct powers of $v$, and the chosen edge contains at least two terms.

Apply Proposition~\ref{4.14} with $W=1-z$, and put $G'=x^{n_-}Q$. Since $W' /W=-x^n /z$, we get $G'_{k,m}=G_{k-1,m}$ for $(k,m)$ on the lower supporting line, $G'_{k-1,m}=G_{k,m}$ for $(k,m)$ on the upper supporting line, and $G'_{k,m}=G_{k,m}$ for $p_{1}k+p_{2}m\notin\{n_-,n_+-p_{1}\}$. Both supporting lines are a distance $n /p_{1}>1$ apart along each row, so these changes do not interact, and $G'$ has rays and coefficients $0$ or 1 in its other rows. Thus $G'$ is a diagram. Taking $M_v$ and using Proposition~\ref{4.13}(a) gives (a).

For (b), Proposition~\ref{4.13}(c) gives $M(t^2+\lvert \phi \rvert^2)=M_v \mathcal{Y}(t;a,b)$. Divide each $\sigma_i$ by its lowest power of $v$; this preserves $\lvert \sigma_i \rvert$. Let $d$ be the larger degree. If neither $\sigma_i$ has a term of degree $k$ with $0<k<d$, then both polynomials are either signed monomials or binomials in $v^d$, with at least one of them a binomial. Up to exchange, $(a,b)$ has the law of a pair in $E$. If this were not the case, then apply Proposition~\ref{4.14} to $\phi$ in degree $d$ with $W=1$ and $y$ fixed. The constant coefficient is $\pm 1\pm y$, and the leading coefficient is either $\pm1$, $\pm y$, or $\pm 1\pm y$, so their moduli have one of the same three laws. The polynomial $\tilde{Q}$ that Proposition~\ref{4.14} gives here is nonzero in $\mathbb{Z}[v,y]$, and hence $M(\tilde{Q})\geq1$. Taking $M_y$ and using Proposition~\ref{4.13}(a) gives the result.

For (c), in the first case use (a) with $s=0,\, u=t^2/(t^2 +(a+b)^2)$ and $M(G')\geq1$. In the second case use (a) with $u=0$, then (b). Let $t \downarrow0$ and use the monotone convergence theorem for logarithms, since $\mathcal{Y}(0;a',b')=\max(a',b')^2$ and $\log\lvert G \rvert$ is integrable.     
\end{proof}
Let $j_{a,b}(t)=\mathbb{E}_w\log\mathcal{Y}(t;a,b)$ and $j_\Psi(t)=\log M(t^2+\lvert \Psi \rvert^2)$. Proposition~\ref{4.13}(d) in $w$, followed by the substitution $u=\cos\vartheta$ in the law of $\ell$, gives \begin{equation}\label{e4h}j_\Psi(t)=2\mathbb{E} \sinh^{-1} \frac{t\ell}{2},\quad j'_\Psi(t)=\mathbb{E} \frac{\ell}{\sqrt{1+t^2 \ell^2 /4}}= \frac{4}{\pi} \frac{\tan^{-1}t}{t}.\end{equation} Similarly, $\mathbb{E}\log\ell=0$ and Proposition~\ref{4.13}(c) give \begin{equation}\label{e4i}j_{\ell,\ell}(t)=2\mathbb{E}\sinh^{-1} \frac{t}{2\ell},\quad j'_{\ell,\ell}(t)=\mathbb{E}(\ell^2+t^2 /4)^{-1/2}=\pi^{-1}\mathcal{A}(t /4).\end{equation}
By \eqref{e4i}, Proposition~\ref{4.17} and $t(\log(16 /t)-1)\leq 16e^{-2}$, we have \begin{equation}\label{e4j}\pi j'_{\ell,\ell}(t)\geq  \log(16 /t)-t /12\qquad(0<t\leq 2).\end{equation}
\begin{lemma}
\label{4.18}
There is an absolute $\lambda>0$ for which every wide $G$ satisfies \[\int_{0}^{1}\bigl(L_G(t)-L_\Psi(t)\bigr)\,dt\geq 1/14+\lambda.\]
\end{lemma}
\begin{proof}
For the pair in Proposition~\ref{4.16}(c), $M_w\mathcal{Y}(t;a',b')\geq t^2+M_w \max(a',b')^2$ by parts (a) and (c) of Proposition~\ref{4.13}. For $(\ell,1)$, we have $\mathbb{E}\log\max(\ell,1)\geq \frac{\log6}{6}$ since the trapezoidal rule with nodes $\pi/6, \pi /3, \pi /2$ underestimates the integral of the concave function $\log(2\sin\vartheta)$. For $(\ell,\tilde{\ell})$, we have $\max(\ell,\tilde{\ell})\geq\sqrt{2}$. In both cases, $M_w\mathcal{Y}(t;a',b')\geq t^2+ 1.8$. The chord of $\log(1.8+x)$ on $[0,1]$ and $j_\Psi(t)\leq 4t /\pi$ give \[\int_{0}^{1}(L_G-L_\Psi)\,dt\geq \frac{2}{3 }\log1.8+ \frac{1}{3}\log2.8- 2/\pi>0.098.\] For $(\ell,\ell)$, integrate \eqref{e4j} and \eqref{e4h} with weight $1-t$, using $\frac{1}{t}\tan ^{-1}t\leq1-t^2 /3+ t^4 /5$. This gives \[\pi\int_{0}^{1} (j_{\ell,\ell}-j_\Psi)\,dt\geq 2\log2 - 5/4- 1 /72+ 19/225.\] The second term in Proposition~\ref{4.16}(c) is $4t^2 /(t+\sqrt{t^2+16})^2\geq t^2 /7$ for $t\leq1$. By Jensen's inequality, $M_w \mathcal{Y}(t; \ell,\ell)\leq (t+ \sqrt{t^2+8})^2 /4\leq 2+2t$. Thus $\log M(t^2+\lvert G \rvert^2)-j_{\ell,\ell}(t)\geq\log(1+t^2 / (14+14t))\geq t^2 /(14+15t)$. Jensen's inequality for $1 /(14+15t)$ under the density $ 3t^2$ gives $\int_{0}^{1}t^2 / (14+15t)\,dt\geq 4 /303$. Thus $\int_{0}^{1} (L_G-L_\Psi)\,dt$ exceeds $0.079>1 /14+ 0.0075$.
\end{proof}

\subsection{Bisection of Diagrams}\label{EvenOdd}
Let $J_G=\int_{1}^{2}L_G(t)\,dt$ and $\mu_G=M(G)^2$. The \textit{even} and \textit{odd} parts of $G$ are the diagrams $G_{0}$ and $G_{1}$ respectively with $G(z,w)=G_0(z^2,w)+zG_1(z^2,w)$.

\begin{lemma}\label{4.19}
For every diagram $G$, $e^{J_G}\geq1+e^2\mu_G/16$ and, with $c= e^2/16-3/20$ and $\Upsilon_G= \mu^2_G/48(e^{J_G}-c\mu_G)^2$, we have \[\mathcal{T}(G)\geq  \frac{1}{2}(\mathcal{T}(G_{0})+\mathcal{T}(G_{1}))+J_G+\Upsilon_G-\frac{4}{\pi}\log2.\]If in addition $G$ is wide, then $J_G+\Upsilon_G> \frac{4}{\pi}\log2$.
\end{lemma}

\begin{lemma}
\label{4.20}
Every $G$ satisfies $M(1/4+\lvert G \rvert^2)>1.85$ and $M(1+\lvert G \rvert^2)>3.2$. 
\end{lemma}
\begin{proof}
We first consider interval diagrams and wide diagrams. For $0<s\leq1$, \eqref{e4h} gives \[j_\Psi(s)= \frac{4}{\pi}\sum_{k\geq 0} \frac{(-1)^k s^{2k+1}}{(2k+1)^2}.\] Truncation at $k=1,7$ gives $j_\Psi( 1 /2)> \log 1.85$ and $j_\Psi(1)>\log 3.2$. For wide diagrams apply Proposition~\ref{4.16}(c). For $(\ell,\ell)$, integration of \eqref{e4j} gives $\pi j_{\ell,\ell}(s)\geq s\left( 1+ \log \frac{16}{s} \right)-s^2 /24$. For $(\ell,\tilde{\ell})$, $\ell^2+(\tilde{\ell})^2=4$ gives $\mathcal{Y}(s;\ell,\tilde{\ell})\geq (s+\sqrt{s^2+8})^2 /4$. For $(\ell,1)$, $s^2+6^{1/3}$ from the proof of Lemma~\ref{4.18} suffices at $s= 1 /2$. At $s=1$, write $\mathcal{Y}=(2+\ell^2)(1-u)$ with $h=u(1-u)=\ell^2 /(2+\ell^2)^2\leq 1/8$ and $u <3 /20$ the smaller root. Then $-\log(1-u)\leq u+u^2 / 2(1-u)\leq 4h /3$. Proposition~\ref{4.13}(d) gives $M(2+\ell^2)=2+\sqrt{3}$ and, by differentiating $\mathbb{E}(a+\ell^2)^{-1}$ at $a=2$, $\mathbb{E}h= 1/6\sqrt{3}$. Thus $M_w\mathcal{Y}\geq(2+\sqrt{3})e^{-2/9\sqrt{3}}>3.2$. As for non-wide, non-interval diagrams, both rays are simple, and hence by translation and shear we may assume $G=\Psi+C$ with $C$ nonzero. Each nonzero row of $C$ consists of one monomial $z^{k_m}w^m$: two distinct extreme degrees would give a segment of length at least two in the Newton polygon, which also contains $(0,0),\,(0,1)$.

Let $\mathcal{N}$ be the set of these $m$. The polygon lies between $k=\lambda(m)$ and $k=1+\lambda(m)$ for some rational affine $\lambda$. Indeed, its sections $[k_-(m),k_+(m)]$ have length at most one. The concave function $k_+-1$ is below the convex function $k_-$, so an affine function separates them. At any $ m_* \in\mathcal{N} $ this line passes through $(k_{m_*},m_*)$. The finitely many vertex constraints on its slope have rational endpoints, so take the slope $p /q$ in lowest terms with $q>0$. With $j_{0}=qk_{m_*}-pm_*$, we have $j_{0}\leq qk-pm\leq j_{0}+q$ throughout and $qk_m-pm=j_{0}$ for $ m \in\mathcal{N} $. The surjective torus map $(z,w)=(x^q,vx^{-p})$ preserves Haar measure and gives \[x^{-j_{0}}G=P /(1-x^q),\quad P=T(1-x^q)+x^i-vx^j,\quad T=\sum_{m \in\mathcal{N}}v^m,\] where $i=-j_{0}$, $j=-p-j_{0}$ lie in $[0,q]$ and $\gcd(i-j,q)=1$. Since $M_x(1-x^q)=1$, apply \eqref{e4g} in degree $q$ to $\lvert P \rvert^2+s^2\lvert 1-x^q \rvert^2$.

If either $i$ or $j$ is one of $0,q$, write $P_{0}=[x^0]P,\,P_q=[x^q]P,\,\sigma=P_0+P_q$. For the pair $(P,s(1-x^q))$, the matrix in \eqref{e4g} at zero is $\begin{bmatrix} P_{0} & -s \\  s & -\bar{P}_q  \end{bmatrix}$. The larger eigenvalue of $\Phi(0)^{\ast}\Phi(0)$ is at least half its trace plus the off-diagonal modulus, giving \[M_x(s^2+\lvert G \rvert^2)\geq (s+ \lvert \sigma \rvert/2)^2+\lvert P_{0}-\sigma /2 \rvert^2.\] An extreme coefficient of $P_{0}- \sigma /2$ is 1 since $P_0-\sigma/2$ equals $T$ plus terms of degree $0,1$. Thus $M_v \lvert P_{0}-\sigma /2 \rvert^2\geq1$ by Proposition~\ref{4.13}(b). If exactly one of $i,j$ is $0$ or $q$, then $\lvert \sigma \rvert=1$, giving $1+(s+ 1/2)^2$. If each is one of $0,q$, then $\sigma=1 - v$ and the chord bound for $\log(s+t)$ on $[0,1]$ gives $M(s^2+\lvert G \rvert^2)\geq1 +s^2\left( 1+ s^{-1} \right)^{4/\pi}\geq1+s^2+4s /\pi$.

Otherwise $0<i,j<q$ and $i \neq j$. Put $b_T= s^2+ \lvert T \rvert^2,\,D=x^i-vx^j$. Rotate $(P,s(1-x^q))$ by the unitary matrix $b_T^{-1/2} \begin{bmatrix} \bar{T} &s\\-s& T \end{bmatrix}$, then multiply the second polynomial by $x^{-\min(i,j)}$. The first polynomial is $\sqrt{b_T}(1-x^q)+\bar{T}D /\sqrt{b_T}$. The second has degree $<q$ and constant coefficient modulus $s /\sqrt{b_T}$. Thus $\Phi(0)$ is lower triangular with diagonal $\sqrt{b_T},\sqrt{b_T}$ and off-diagonal modulus $s /\sqrt{b_T}$. Its squared norm is $b_T \exp(2\sinh^{-1} (s /2b_T))$. The function $\zeta(r)=r+2\sinh^{-1}(se^{-r}/2)$ is convex on $\mathbb{R}$ and increasing for $se^{-r}\leq1$. Since $\mathbb{E}\log b_T\geq\log(1+s^2)$ by parts (a) and (b) of Proposition~\ref{4.13}, Jensen's inequality gives, with $b=1+s^2$, \[M(s^2+\lvert G \rvert^2)\geq e^{\zeta(\log b)}=b+s^2 / 2b+ s \sqrt{1+ s^2/4b^2}.\] Each bound exceeds $1.85$ at $s=1 /2$ and $3.2$ at $s=1$, which completes the proof.
\end{proof}

\begin{proof}
[Proof of Lemma~\ref{4.19}]
Use uniform measure on $[1,2]$ for $M_\tau$, $M_t$ and $\mathbb{E}_t$. Proposition~\ref{4.13}(a) gives $e^{J_G}\geq M_\tau(1+\mu_G /\tau^2)\geq 1+e^{2}\mu_G /16$. Put $S_{0}=G_{0}(z^2,w),\, S_{1}=zG_1(z^2,w)$. In $\prod_{k=1,2} (1+\lvert S_{0} +(-1)^k S_{1}\rvert^2/t^2)$, the constant and quadratic terms sum to at least $(\prod_{i}(1+4\lvert S_i \rvert^2 /t^2))^{1/2}$ by the arithmetic--geometric mean inequality. The quartic term has geometric mean $\mu_G^2 /t^4$ since $S_{0}\pm S_{1}=G(\pm z,w)$. Proposition~\ref{4.13}(a) and $-\log(1-x)\geq x$ give \begin{equation}\label{e4k}L_G(t)\geq  \frac{1}{4}\sum_{i=0,1}L_{G_i}(t /2)+ \frac{\mu^2_G}{2M(t^2+\lvert G \rvert^2)^2}.\end{equation} For $\tau\leq2\leq t$, Proposition~\ref{4.13}(a) gives $e^{L_G(\tau)}\geq e^{L_G(t)}-\mu_G /t^2+\mu_G /\tau^2$. Taking $M_\tau$ yields $e^{L_G(t)}\leq e^{J_G}-e^{2}\mu_G /16+ \mu_G /t^2$. Under the density $24t^{-4}$ on $[2,\infty)$, $t^{-2}$ has mean $3 /20$, so Jensen's inequality for $x^{-2}$ bounds the integral of the last term of \eqref{e4k} below by $\Upsilon_G$. Integrate \eqref{e4k} from $2$ to $V$, substitute $t /2$ on the right and subtract $\int_{1}^{V}L_\Psi$. By \eqref{e4e}, letting $V\to\infty$ gives \[\mathcal{T}(G)\geq J_G+ \frac{1}{2} \sum_{i}\mathcal{T}(G_i)+\Upsilon_G-\lim_{V\to \infty}\int_{V /2}^{V}L_\Psi.\] The limit is $\frac{4}{\pi}\log2$ since $L_\Psi(t)=2\mathbb{E}\sinh^{-1}(\ell/2t)$ by Proposition~\ref{4.13}(d).

For wide $G$, take $(a',b')$ as in the proofs of parts (b) and (c) of Proposition~\ref{4.16}. Write $Z_{a,b}=M_{t,v}(\mathcal{Y}(t;a,b) /t^2)$ and $Z_{a',b'}=M_{t,w}(\mathcal{Y}(t;a',b')/t^2)$ for $(a',b')\in E$. For $(a',b')=(\ell,\tilde{\ell})$, $\mathcal{Y}(t;\ell,\tilde{\ell})\geq M_y(t^2+2\lvert 1+y \rvert^2)$ as in Lemma~\ref{4.20}. Jensen's inequality at $t= 3/2$ for the convex function $\log\left( 1+ 2\lvert 1+y \rvert^2/t^2 \right)$ and Proposition~\ref{4.16}(c) give $J_G\geq2\log((3+\sqrt{41}) /6)>0.8985> \frac{4}{\pi}\log2$.

Let $t_{1}=27/8e$, $t_{2}= 128 /27e$ be the geometric means of $t$ on the halves of $[1,2]$. For $S=G$ or $S=a'+b'y$, we have that $\mathbb{E}\log(1+ \lvert S \rvert^2 /t^2)$ is convex in $\log t$, so \begin{equation}\label{e4l}M_tM(1+\lvert S \rvert^2/t^2)\geq  \prod_{i=1,2} M(1+ \lvert S \rvert^2 /t_i^2)^{1/2}.\end{equation} For $b'=\ell,1$ respectively, take $(s,p,q,K)=(1 /2,t^2+ 1/4, 4, 1.85)$ and $(1,t^2+7 /2, 5 /3, 3.2)$. Put $D=p+q\ell^2,\,d=M_wD= \frac{1}{2}(p+2q+\sqrt{p(p+4q)})$ by Proposition~\ref{4.13}(d). Then $D\geq t^2+(\ell+b')^2+s^2$ because $2\ell\leq 3 /2+2\ell^2 /3$.

In the first case of Proposition~\ref{4.16}(b), take $u=t^2 /(p+qa^2),\,r=t \sqrt{1-s^2 /(p+qa^2)}$, where $(a,b)$ has the law of $(\ell,b')$ (swapping $\sigma_0,\sigma_1$ if necessary), so $p+qa^2$ has the law of $D$. Proposition~\ref{4.16}(a) and Lemma~\ref{4.20} give \begin{equation}\label{e4m}e^{L_G(t)}\geq M_w\mathcal{Y}(t\sqrt{1-s^2/D};\ell,b') /t^2+K /d.\end{equation}

For $t=t_{1},t_{2}$ and $g=0,s^2$ put $r_g=t\sqrt{1-g /D}$. Regard $ F_g=D\mathcal{Y}(r_g;\ell,b') $ as a function of $\vartheta$. We have \begin{equation}\label{e4n}\frac{M_w\mathcal{Y}(r_g;\ell,b')}{t^2}\geq \zeta_{g}(t):=\frac{\left( \prod_{0\leq j\leq 7}F_g\left( \frac{(2j+1)\pi}{32} \right) \right)^{1/8}}{t^2d(1+(2 /3)^{16})^{1/4}}.\end{equation} For fixed $y$, put $W=(1-w)(1+y)$ if $b'=\ell$, and $W=1-w+y$ otherwise. Extend $P=D(t^2+ \lvert W \rvert^2)-g t^2$ from the circle as a Laurent polynomial in $w$ with exponents in $[-2,2]$. On $2 /3\leq \lvert w \rvert\leq3 /2$, the real parts of $ D$ and $  t^2+\lvert W \rvert^2 $ are at least $p-q /6$ and $t^2- 2/3$ respectively, since their linear coefficients respectively have moduli at most $q$ and $4$, and since $(\lvert w \rvert+\lvert w \rvert^{-1}) /2\leq 13 /12$. Since $t>6 /5$, we have $(p-q /6)(t^2- 2 /3)>s^2t^2$, so $P$ has no zeroes in this annulus. By Jensen's formula, its geometric mean over $w^{16}=-1$ is at most $M_w(P)(1+ (2 /3)^{16})^{1 / 4}$, since $w^2P$ has degree at most 4 and each root $\lambda$ contributes a ratio $\lvert 1+\lambda^{16}\rvert^{1/16}/\max(1,\lvert \lambda \rvert)\leq (1+(2/3)^{16})^{1/16}$.

Take $M_y$, apply Proposition~\ref{4.13}(c) and pair the conjugate nodes to obtain \eqref{e4n}. At $t_{1},t_{2}$, the geometric means of $\zeta_{s^2}(t)+ K /d$ and $\zeta_0(t)$ exceed $2.408,\,2.25$ for $b'=\ell$ and $2.395,\,2.17$ for $b'=1$ respectively. By \eqref{e4l}, \eqref{e4m} and \eqref{e4n}, these bound $e^{J_G}$ and $Z_{\ell,b'}$ below.

In the second case of Proposition~\ref{4.16}(b), put $Z=Z_{a,b}$. By Proposition~\ref{4.13}(a), Lemma~\ref{diagM} and Proposition~\ref{4.16}(a) with $s=0,\,u=t^2 /(t^2+(a+b)^2)$, we have $e^{J_G}\geq Z+ 1 /M_{t,v}(t^2+(a+b)^2)$. Proposition~\ref{4.13}(c) gives $\sqrt{t^2+(a+b)^2}\leq2\sqrt{\mathcal{Y}}-t$. Jensen's inequality for the concave function $x\mapsto\log(2e^{x}-1)$ at $x=\log(\sqrt{\mathcal{Y}} /t)$ yields \begin{equation}\label{e4o}e^{J_G}\geq Z+(\frac{e^2}{16}) /(2\sqrt{Z}-1)^2.\end{equation} The right-hand side increases for $Z\geq2$. Proposition~\ref{4.16}(b) and $M\leq\mathbb{E}$ give $Z\geq Z_{a',b'}+1 /\mathbb{E}_{t,w}(t^2+(a'+b')^2)$. For $(\ell,\ell)$ this exceeds $2.25+ 3 /31$, and for $(\ell,1)$ it exceeds $2.17+ 1/8$. Thus \eqref{e4o} again gives $e^{J_G}>2.408,\,2.395$ respectively. Use $\mu_G\geq1$ for $(\ell,\ell)$. For $(\ell,1)$, Proposition~\ref{4.16}(c) gives $\mu_G\geq6^{1/3}>1.8$ as in Lemma~\ref{4.18}. If $e^{J_G}\geq2.42$, then $J_G> \frac{4}{\pi}\log2$.

Otherwise, for $(X,m)=(2.408,1),\,(2.395,1.8)$ respectively, $c>0.31$ gives \[J_G+\Upsilon_G>\log X+ \frac{m^2}{48(2.42-0.31m)^2}> \frac{4}{\pi}\log2\] and this completes the proof.
\end{proof}

\begin{proof}
[Proof of Proposition~\ref{4.9}]
Choose $k_{0},k_{1}$ so that both rays vanish below $k_{0}$ and equal $1$ from $k_{1}$ onwards. After passing $n$ times to an even or odd part, each ray respectively has the form $\alpha(2^nk+r)$ or $\beta(2^nk+r)$, where $0\leq r<2^n$. For $2^n>k_{1}-k_{0}$, each residue class intersects $[k_{0},k_{1})$ at most once, so these rays are simple. We have $\mathcal{T}(G)\geq -1/14$ for every $G$, by induction on the least $n$ after which all rays are simple, with Lemma~\ref{4.11} providing the base case. All other diagrams are wide, so Lemma~\ref{4.19} gives $\mathcal{T}(G)\geq \frac{1}{2}\sum_{i}\mathcal{T}(G_i)\geq-1/14$. If either of the rays is not simple, \eqref{e4e} and Lemma~\ref{4.18} now give $\pi\mathcal{E}(G)\geq\lambda$. Lemma~\ref{4.11} gives the positive infimum for non-interval diagrams with simple rays, and interval diagrams have $\mathcal{E}=0$.
\end{proof}

\section{Further Questions}\label{Further}
The author believes much remains to be said about Theorem~\ref{3.1}. Above all, we ask the following.
\begin{question}
Are there analogues of Theorem~\ref{3.1} for groups with torsion?
\end{question}
This is particularly significant because much of the theory of inverse Littlewood problems already extends to more general groups, including those with torsion~\cite{green_quantitative_2008}. It would therefore be all the more remarkable to recover Theorem~\ref{3.1} in such settings, since its proof and even its statement fail immediately for groups like $\mathbb{F}_2^n$. Of course much of the theorem as it is remains opaque: what are the least admissible values of $\nu(B)$? Can one quantify the various rates of convergence?  
The most interesting question pertaining to Littlewood's conjectures appears to be whether Theorem~\ref{4.6} extends to every $N$. Even finding an explicit $N_{0}$ in Theorem~\ref{4.6} should be impossible with our indirect methods; in particular it is not clear to the author how to replace the compactness and contradiction arguments in the proofs of Theorems~\ref{3.1} and~\ref{4.6}. We believe that a proof for every $N$, if indeed that claim is true to start with, would require substantively novel ideas and methods beyond the tools of this paper. A precise statement would be the following.\footnote{This is proven true in~\cite[Theorem 3.1]{alsalem_every_2026} with $\xi=1/32000$. A weaker form of this, namely without the $\xi$ term, is what some authors call the `strong Littlewood conjecture'~\cite{bloom_green_2026, green_littlewood_2006}.}\begin{conjecture}\label{5.6}
There is an absolute $\xi>0$ such that every non-progression $A\subset \mathbb{Z}$ of size $N$, where $N$ is any integer $N\geq 1$,  satisfies \[\lVert\widehat{1_A}\rVert_1\geq \lVert\widehat{1_{[N]}}\rVert_1+\xi.\]
\end{conjecture}

\newpage
\section*{Acknowledgements and Tool Use}
\addcontentsline{toc}{section}{Acknowledgements and Tool Use}

The author is grateful to Sean Eberhard for preparing a Lean formalisation~\cite{eberhard_lean_2026} of the first version of this paper. Our formalisation~\cite{alsalem_lean_2026} is based on his but follows the paper more closely.

The proofs are due to GPT 6.2 Astra. The author used Claude Opus 5.5 for assistance with writing and simplifying Astra's output. The author takes responsibility for all claims and any errors therein.

\addcontentsline{toc}{section}{References}
\bibliographystyle{amsplain}
\bibliography{Littlewood}

@article{bloom_green_2026,
  author  = {Bloom, Thomas F. and Green, Ben},
  title   = {Remarks on the inverse {L}ittlewood conjecture},
  journal = {Q. J. Math.},
  volume  = {77},
  number  = {3},
  pages   = {541--552},
  year    = {2026},
  doi     = {10.1093/qmath/haag016},
  note    = {arXiv:2602.16482},
}

@article{hardy_new_1948,
  author  = {Hardy, G. H. and Littlewood, J. E.},
  title   = {A new proof of a theorem on rearrangements},
  journal = {J. London Math. Soc.},
  volume  = {23},
  pages   = {163--168},
  year    = {1948},
  doi     = {10.1112/jlms/s1-23.3.163},
  number  = {3},
}

@article{mcgehee_hardys_1981,
  author  = {McGehee, O. Carruth and Pigno, Louis and Smith, Brent},
  title   = {Hardy's inequality and the {$L^1$} norm of exponential sums},
  journal = {Ann. of Math. (2)},
  volume  = {113},
  number  = {3},
  pages   = {613--618},
  year    = {1981},
  doi     = {10.2307/2007000},
}

@article{konjagin_problem_1982,
  author  = {Konjagin, S. V.},
  title   = {On a problem of {L}ittlewood},
  journal = {Math. USSR-Izv.},
  volume  = {18},
  number  = {2},
  pages   = {205--225},
  year    = {1982},
  doi     = {10.1070/IM1982v018n02ABEH001386},
}

@article{green_littlewood_2006,
  author  = {Green, Ben and Konyagin, Sergei},
  title   = {On the {L}ittlewood problem modulo a prime},
  journal = {Canad. J. Math.},
  volume  = {61},
  number  = {1},
  pages   = {141--164},
  year    = {2009},
  doi     = {10.4153/CJM-2009-007-4},
}

@article{klemes_finite_2002,
  author  = {Kleme{\v{s}}, Ivo},
  title   = {Finite {T}oeplitz matrices and sharp {L}ittlewood conjectures},
  journal = {St. Petersburg Math. J.},
  volume  = {13},
  number  = {1},
  pages   = {27--40},
  year    = {2002},
}

@article{petridis_l1_2013,
  author  = {Petridis, Giorgis},
  title   = {The {$L^1$}-norm of exponential sums in {$\mathbf{Z}^d$}},
  journal = {Math. Proc. Cambridge Philos. Soc.},
  volume  = {154},
  number  = {3},
  pages   = {381--392},
  year    = {2013},
  doi     = {10.1017/S0305004112000588},
}

@article{Oberwolfach_2025,
  author  = {Matom{\"a}ki, Kaisa and Maynard, James and Soundararajan, Kannan and Wooley, Trevor D.},
  title   = {Analytic {N}umber {T}heory},
  journal = {Oberwolfach Rep.},
  volume  = {22},
  number  = {4},
  pages   = {2701--2764},
  year    = {2025},
  doi     = {10.4171/OWR/2025/51},
}

@misc{chen_counterexample_2026,
  author  = {Chen, Dijia},
  title   = {A counterexample to {W}ooley's {$L^1$} question for {B}eatty sequences},
  note    = {arXiv:2611.01494},
  year    = {2026},
}

@article{green_freimans_2006,
  author  = {Green, Ben and Ruzsa, Imre Z.},
  title   = {Freiman's theorem in an arbitrary abelian group},
  journal = {J. London Math. Soc. (2)},
  volume  = {75},
  number  = {1},
  pages   = {163--175},
  year    = {2007},
  doi     = {10.1112/jlms/jdl021},
  note    = {arXiv:math/0505198},
}

@book{tao_additive_2006,
  author    = {Tao, Terence and Vu, Van H.},
  title     = {Additive Combinatorics},
  series    = {Cambridge Studies in Advanced Mathematics},
  volume    = {105},
  publisher = {Cambridge University Press},
  address   = {Cambridge},
  year      = {2006},
  doi       = {10.1017/CBO9780511755149},
}

@article{macbeath_1953,
  author  = {Macbeath, A. M.},
  title   = {On measure of sum sets. {II}. {T}he sum-theorem for the torus},
  journal = {Proc. Cambridge Philos. Soc.},
  volume  = {49},
  pages   = {40--43},
  year    = {1953},
  doi     = {10.1017/S0305004100028012},
  number  = {1},
}

@article{roth_1964,
  author  = {Roth, K. F.},
  title   = {Remark concerning integer sequences},
  journal = {Acta Arith.},
  volume  = {9},
  number  = {3},
  pages   = {257--260},
  year    = {1964},
  doi     = {10.4064/aa-9-3-257-260},
}

@article{matousek_spencer_1996,
  author  = {Matou{\v{s}}ek, Ji{\v{r}}{\'\i} and Spencer, Joel},
  title   = {Discrepancy in arithmetic progressions},
  journal = {J. Amer. Math. Soc.},
  volume  = {9},
  number  = {1},
  pages   = {195--204},
  year    = {1996},
  doi     = {10.1090/S0894-0347-96-00175-0},
}

@misc{green_approximate_2014,
  author  = {Green, Ben},
  title   = {Approximate algebraic structure},
  note    = {arXiv:1404.0093},
  year    = {2014},
}

@book{garnett_bounded_2007,
  author    = {Garnett, John B.},
  title     = {Bounded Analytic Functions},
  edition   = {Revised first},
  series    = {Graduate Texts in Mathematics},
  volume    = {236},
  publisher = {Springer},
  address   = {New York},
  year      = {2007},
  doi       = {10.1007/0-387-49763-3},
}

@book{rudin_real_1987,
  author    = {Rudin, Walter},
  title     = {Real and Complex Analysis},
  edition   = {Third},
  publisher = {McGraw-Hill},
  address   = {New York},
  year      = {1987},
}

@book{grafakos_classical_2014,
  author    = {Grafakos, Loukas},
  title     = {Classical {F}ourier Analysis},
  edition   = {Third},
  series    = {Graduate Texts in Mathematics},
  volume    = {249},
  publisher = {Springer},
  address   = {New York},
  year      = {2014},
  doi       = {10.1007/978-1-4939-1194-3},
}

@book{knapp_basic_2016,
  author    = {Knapp, Anthony W.},
  title     = {Basic Real Analysis},
  edition   = {Digital second},
  publisher = {Anthony W. Knapp},
  address   = {East Setauket, NY},
  year      = {2016},
  doi       = {10.3792/euclid/9781429799997},
}

@misc{green_open_2026,
  author       = {Green, {B}en},
  title        = {100 open problems},
  howpublished = {Manuscript},
  year         = {2026},
  note         = {\url{https://people.maths.ox.ac.uk/greenbj/papers/open-problems.pdf}},
}

@article{green_quantitative_2008,
  author  = {Green, Ben and Sanders, Tom},
  title   = {A quantitative version of the idempotent theorem in harmonic analysis},
  journal = {Ann. of Math. (2)},
  volume  = {168},
  number  = {3},
  pages   = {1025--1054},
  year    = {2008},
  doi     = {10.4007/annals.2008.168.1025},
}

@misc{alsalem_every_2026,
  author = {Alsalem, {A}bdulaziz E.},
  title  = {The strong {L}ittlewood conjecture for every {$N$} and a simpler inverse theorem},
  year   = {2026},
  note   = {arXiv:2612.39753},
}

@misc{alsalem_lean_2026,
  author       = {Alsalem, Abdulaziz E.},
  title        = {A proof of the inverse and strong {L}ittlewood conjectures in {L}ean},
  howpublished = {version 1.0, Zenodo},
  year         = {2026},
  note         = {\url{doi.org/10.5281/zenodo.25592326}},
}

@misc{eberhard_lean_2026,
  author       = {Eberhard, Sean},
  title        = {Lean formalization of strong and inverse {L}ittlewood conjectures},
  howpublished = {version 1.0, Zenodo},
  year         = {2026},
  note         = {\url{doi.org/10.5281/zenodo.25019977}},
}
\end{document}